\documentclass[11pt,a4paper]{article}
\usepackage[a4paper,hmargin=25mm,top=23mm,bottom=24mm]{geometry}
\usepackage{amsmath,amssymb,amsthm,graphicx}
\usepackage{tikz}
\usetikzlibrary{arrows.meta,decorations.pathreplacing}
\usepackage[hidelinks,unicode]{hyperref}
\hypersetup{
  pdftitle={The Dimension Formula for Spline Spaces over Arbitrary Rectangular T-Meshes},
  pdfauthor={Xinyang Zhao, Jiansong Deng, Xinyu Wu},
  pdfkeywords={Splines over T-meshes, dimension formula, T-cycle, Hermite interpolation, smoothing cofactors}
}

\DeclareMathSizes{10.8}{10.95}{8}{5}
\DeclareMathSizes{11}{10.95}{8}{5}
\DeclareMathSizes{9.4}{9}{7}{5}
\DeclareMathSizes{10.5}{10.95}{7}{5}
\DeclareMathSizes{8.8}{9}{6}{5}
\DeclareMathSizes{7.5}{7}{5}{5}
\DeclareMathSizes{8.7}{9}{6}{5}
\DeclareMathSizes{15.6}{14.4}{10.95}{8}
\DeclareMathSizes{11.6}{12}{8}{6}
\DeclareMathSizes{13}{12}{9}{6}
\DeclareMathSizes{8.2}{8}{6}{5}
\DeclareMathSizes{7.4}{7}{5}{5}
\DeclareMathSizes{9.3}{9}{7}{5}
\DeclareMathSizes{8.4}{8}{6}{5}

\pgfdeclarelayer{paper}
\pgfsetlayers{paper,main}
\newsavebox{\meshbox}
\newenvironment{meshdiagram}[2]{%
  \def\meshwidth{#1}%
  \setlength{\fboxsep}{#2}%
  \begin{lrbox}{\meshbox}%
  \linespread{1}\fontsize{10}{12}\selectfont\ignorespaces
}{%
  \end{lrbox}%
  \raisebox{\depth}{\resizebox{\meshwidth}{!}{\colorbox{white}{\usebox{\meshbox}}}}%
}

\numberwithin{equation}{section}
\newtheorem{theorem}{Theorem}[section]
\newtheorem{lemma}[theorem]{Lemma}
\newtheorem{proposition}[theorem]{Proposition}
\newtheorem{corollary}[theorem]{Corollary}
\theoremstyle{definition}

\newtheorem{example}[theorem]{Example}
\theoremstyle{remark}
\newtheorem{remark}[theorem]{Remark}
\newcommand{\Tmesh}{\mathcal T}
\newcommand{\Fset}{\mathcal F}
\newcommand{\Vset}{\mathcal V}
\newcommand{\Eset}{\mathcal E}
\newcommand{\Pmn}{\mathcal P_{m,n}}
\newcommand{\R}{\mathbb R}
\newcommand{\N}{\mathbb N}
\DeclareMathOperator{\rank}{rank}
\DeclareMathOperator{\diag}{diag}
\newcommand{\id}{\mathrm I}
\newcommand{\transpose}{\mathsf T}
\newcommand{\secref}[1]{Section~\ref{#1}}

\allowdisplaybreaks[2]
\newcommand{\email}[1]{\href{mailto:#1}{\texttt{#1}}}
\title{The Dimension Formula for Spline Spaces\\
       over Arbitrary Rectangular T-Meshes}
\newcommand{\authorblock}[2]{%
  \makebox[.333\linewidth]{%
    \begin{tabular}[t]{@{}c@{}}%
      \large #1\\[2pt]%
      \footnotesize\email{#2}%
    \end{tabular}}%
}
\author{%
  \authorblock{Xinyang Zhao}{zxy54321@mail.ustc.edu.cn}%
  \authorblock{Jiansong Deng}{dengjs@ustc.edu.cn}%
  \authorblock{Xinyu Wu}{xinyu97@ustc.edu.cn}%
}
\date{}

\makeatletter
\renewcommand{\maketitle}{%
  \begingroup
  \centering
  {\huge \@title\par}
  \vspace{1.0em}
  \@author\par
  \endgroup
  \vspace{1.05em}
}
\makeatother

\renewenvironment{abstract}
  {\par\small\noindent\textbf{Abstract}\quad\ignorespaces}
  {\par}

\begin{document}
\maketitle
\begin{abstract}
We prove that the dimension formula of Deng, Chen and Feng (2006) holds for every standard reduced rectangular T-mesh $\Tmesh$ when $m\ge 2\alpha+1$ and $n\ge 2\beta+1$.
No restrictions are imposed on the number of T-cycles or the relations among them.
For a given bidegree $(m,n)$ and orders of smoothness $(\alpha,\beta)$, the dimension of $S(m,n,\alpha,\beta,\Tmesh)$ thus depends only on the numbers of cells, horizontal interior edges, vertical interior edges and interior vertices.
At the critical bidegree $(2\alpha+1,2\beta+1)$, tensor-product Hermite interpolation gives a linear isomorphism between the spline space and the kernel of the compatibility matrix for the T-vertices.
The homological correction term is then the number of rows of this matrix minus its rank.
To handle cyclic dependencies among T-vertices, we complete $\Tmesh$ to a tensor-product mesh.
With zero boundary Hermite data, the nearest-neighbor residual matrix is nonsingular for every choice of a horizontal or vertical direction at each interior vertex.
We prove this using an energy decomposition for univariate Hermite interpolation and the tensor-product structure of the completed mesh.
Choosing the directions according to the adjacency relations in $\Tmesh$, we recover the original compatibility equations by invertible row operations and thus prove their linear independence.
Comparing the dimension counts from the Hermite and smoothing cofactor representations shows that, at the critical bidegree, this independence is equivalent to surjectivity of the compatibility map for edge cofactors.
Surjectivity is preserved under degree elevation in either variable.
\end{abstract}

\bigskip
\begingroup\footnotesize
\par\endgroup

\section{Introduction}\label{sec:intro}

A T-mesh $\Tmesh$ is a partition of a rectangular domain $\Omega$ into axis-aligned rectangular cells.
A mesh line may terminate in the interior of another mesh line, giving rise to a \emph{T-vertex}.
Let $m,n,\alpha,\beta$ be nonnegative integers and let $\Fset$ denote the set of cells of $\Tmesh$.
We denote by $\Pmn$ the space of bivariate polynomials of degree at most $m$ in $x$ and at most $n$ in $y$.
Following Deng, Chen and Feng~\cite{deng2006dimensions}, we define the spline space over $\Tmesh$ by
\[
 S(m,n,\alpha,\beta,\Tmesh)
 =\bigl\{s\in C^{\alpha,\beta}(\Omega)\mid s|_Q\in\Pmn,\ \forall Q\in\Fset\bigr\}.
\]
Here $s\in C^{\alpha,\beta}(\Omega)$ means that $s$ is $C^\alpha$ across vertical interior edges and $C^\beta$ across horizontal interior edges.
When $\Tmesh$ is clear from the context, we write $S(m,n,\alpha,\beta)$ for this space.

Determining the dimension of a spline space over a T-mesh is a fundamental problem in basis construction and interpolation theory~\cite{deng2006dimensions,deng2008hierarchical,schumaker2012,schumaker2013,zhong2026basis}.
Even when the bidegree, the orders of smoothness and the combinatorial structure of the mesh are fixed, the dimension may vary with the positions of the vertices~\cite{li2011instability,berdinsky2012instability}.
In this paper, we consider bidegrees $(m,n)$ satisfying
\begin{equation}\label{eq:range}
 m\ge 2\alpha+1,\qquad n\ge 2\beta+1.
\end{equation}
In 2006, Deng et~al.~\cite[Theorem~4.2]{deng2006dimensions} stated that for bidegrees in this range,
\begin{equation}\label{eq:dim}
 \begin{aligned}
 \dim S(m,n,\alpha,\beta,\Tmesh)
 ={}&F(m+1)(n+1)-E_h(m+1)(\beta+1)\\
    &-E_v(\alpha+1)(n+1)+V(\alpha+1)(\beta+1),
 \end{aligned}
\end{equation}
where $F$, $E_h$, $E_v$ and $V$ denote the numbers of cells, horizontal interior edges, vertical interior edges and interior vertices, respectively.
Formula~\eqref{eq:dim} suggests that, for fixed bidegree and orders of smoothness, the dimension may depend only on these four combinatorial quantities.

Several methods have been developed to study the dimension formula~\eqref{eq:dim}.
Deng et~al.~\cite{deng2006dimensions} used the B-net method to compute the dimension by identifying the free B\'ezier ordinates on the cells.
Using smoothing cofactors, Huang et~al.~\cite{huang2006smoothing} reduced the dimension problem to a system of algebraic compatibility conditions on the mesh.
The two papers by Schumaker and Wang~\cite{schumaker2012,schumaker2013} give constructions of minimal determining sets and Hermite interpolation operators, respectively.
Both deal with regular T-meshes for which tracing the endpoints of composite edges leads to no cyclic dependencies.
In particular, at the critical bidegree $(2\alpha+1,2\beta+1)$, the Hermite data at the nonhanging vertices form a nodal minimal determining set~\cite[Theorem~3.1]{schumaker2013}.
J\"uttler et~al.~\cite{juttler2026bases} studied spline bases over hierarchical T-meshes refined by cross insertion.
For $\alpha=\beta$ and $m=n=2\alpha+1$, they also used Hermite data at the boundary vertices and the interior crossing vertices.
On a general T-mesh, however, cyclic dependencies may arise among the T-vertices.
For example, when B\'ezier ordinates are determined recursively along composite edges, the same T-vertex may occur more than once on a single recursion path.
In this case, one still needs to show that the resulting system of equations has a unique solution~\cite[p.~279]{deng2006dimensions}.
A similar difficulty arises in ordering the segments in the smoothing cofactor method~\cite[Theorem~3.2]{huang2006smoothing}.

To study such dependencies, Li et~al.~\cite{li2006improvement} introduced the notion of a T-cycle.
They proposed adding virtual vertices to the mesh so that the dimension could be computed as in the case without cyclic dependencies.
Given an interior edge, we extend it in both directions along consecutive collinear interior edges until no further extension is possible.
If both endpoints of the resulting segment are T-vertices, the segment is called a \emph{T-segment}~\cite{guo2015tcycles}.
Guo et~al.~\cite{guo2015tcycles} distinguished between simple and non-simple T-cycles.
For T-meshes with independent simple T-cycles, they analyzed the conformality conditions on the cofactors at vertices shared by T-segments.
They obtained sufficient conditions for~\eqref{eq:dim} in terms of the numbers of vertices on the T-segments.
For more general T-meshes, they derived a criterion for computing the dimension based on an ordering of the segments.
Using the block structure of the conformality matrix, Li and Deng~\cite{li2016smoothing} gave a necessary and sufficient condition for a T-mesh to be diagonalizable.
Under~\eqref{eq:range}, a T-mesh is diagonalizable precisely when its T-segments can be ordered so that each contains at least two vertices lying on none of the preceding segments.
Zhong et~al.~\cite{zhong2026basis} extended an arbitrary T-mesh to a diagonalizable one and constructed a basis for the original spline space by solving elimination equations on the added edges.
Dimensional instability has also been studied for T-meshes with nested T-cycles~\cite{li2019nestedcycles} and for splines of mixed smoothness~\cite{wang2025mixed}.
For splines of highest-order smoothness, Huang and Chen~\cite{huangchen2024stability,huangchen2026} decomposed the set of T-segments.
This reduced the study of dimensional stability to that of rank stability for a matrix associated with the vertices shared by the remaining segments.

Using homological algebra, Mourrain~\cite[Theorem~3.3]{mourrain2014dimension} derived a general expression for the dimension of a spline space over a T-mesh.
Let $\chi$ denote the right-hand side of~\eqref{eq:dim} and write $S=S(m,n,\alpha,\beta,\Tmesh)$.
Then
\begin{equation}\label{eq:homology}
 \dim S=\chi+h,
\end{equation}
where $h=h(m,n,\alpha,\beta,\Tmesh)$ is a nonnegative homological correction term.
It follows from~\eqref{eq:homology} that~\eqref{eq:dim} holds if and only if $h=0$.
Mourrain gave an upper bound for $h$ in terms of an ordering of the T-segments and the distribution of their shared vertices.
In particular, for hierarchical T-meshes obtained by successively subdividing rectangular cells, condition~\eqref{eq:range} implies $h=0$~\cite[Proposition~4.3]{mourrain2014dimension}.
Toshniwal and Villamizar~\cite{toshniwal2020mixed} considered the case in which $h$ vanishes for the prescribed orders of smoothness.
They gave sufficient conditions for $h$ to remain zero when the smoothness is reduced across selected interior edges.
Huang~\cite{huang2026homology} developed a homological decomposition based on segment weights.
The method successively eliminates the direct summands corresponding to T-segments that satisfy a weight condition.
Computing $h$ then reduces to analyzing the remaining summands and the relations among them.

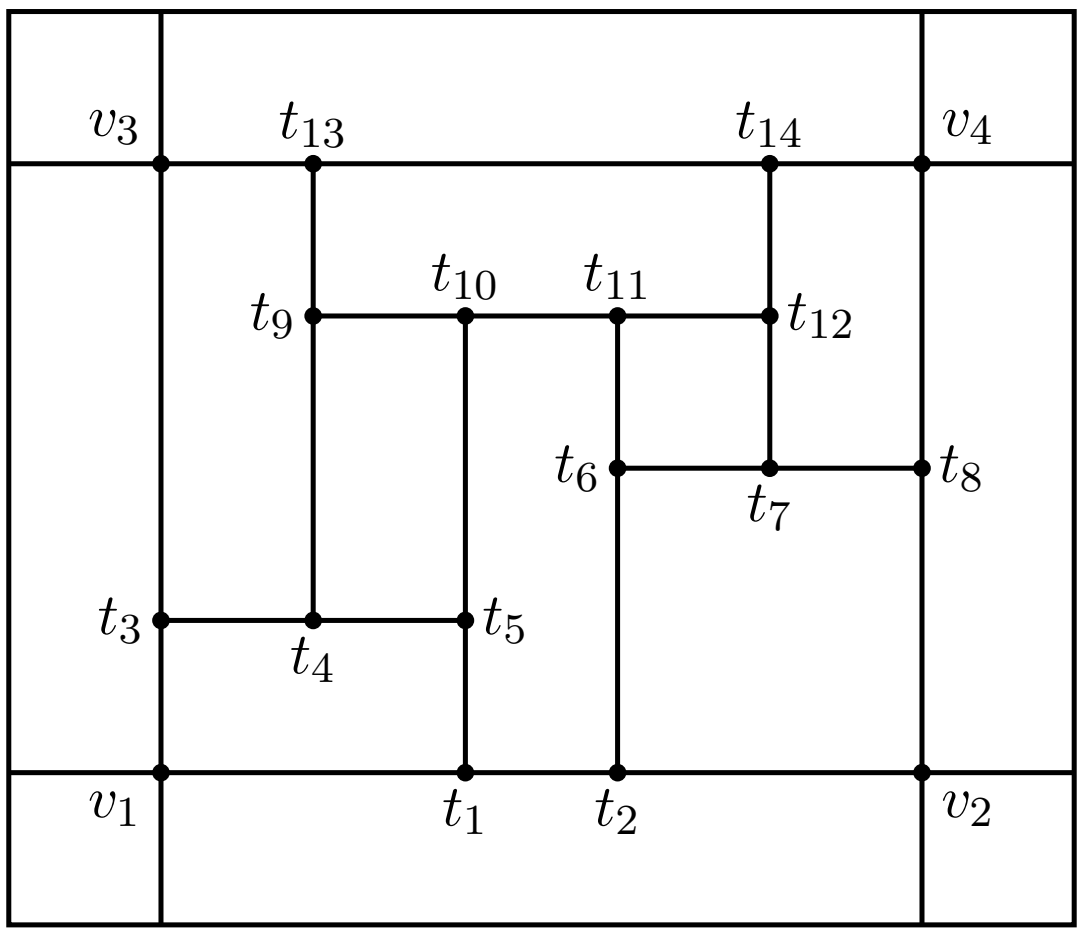
\begin{figure}[!ht]
 \centering
 % Figure 1. The T-mesh with seven T-segments.
 \begin{meshdiagram}{.465\linewidth}{1.79mm}
   \begin{tikzpicture}[x=1cm,y=1cm,draw=black,line width=.33mm,line cap=butt,line join=miter]
     \fill[white,overlay] (-.21,-.21) rectangle (7.21,6.21);
     \draw (0,0) rectangle (7,6);
     \draw (1,0)--(1,6) (6,0)--(6,6)
           (0,1)--(7,1) (0,5)--(7,5);
     \draw (2,4)--(5,4)
           (3,1)--(3,4) (1,2)--(3,2) (2,2)--(2,5)
           (4,1)--(4,4) (4,3)--(6,3) (5,3)--(5,5);
     % The IDs within each group follow (y,x) lexicographic order in Example 5.8.
     % Place each T label on the side without a branch. Leave the boundary unmarked.
     \begin{scope}[every node/.style={inner sep=.55pt,outer sep=0pt,
         font=\fontsize{10.8}{12}\selectfont,text=black}]
       \foreach \i/\xpos/\ypos/\side in {
         1/3/1/below,2/4/1/below,3/1/2/left,4/2/2/below,5/3/2/right,
         6/4/3/left,7/5/3/below,8/6/3/right,9/2/4/left,10/3/4/above,
         11/4/4/above,12/5/4/right,13/2/5/above,14/5/5/above}{
         \fill[black] (\xpos,\ypos) circle[radius=1.65pt];
         \node[\side=2.6pt] at (\xpos,\ypos) {$t_{\i}$};
       }
       \foreach \i/\xpos/\ypos/\side in {
         1/1/1/below left,2/6/1/below right,3/1/5/above left,4/6/5/above right}{
         \fill[black] (\xpos,\ypos) circle[radius=1.65pt];
         \node[\side=3.05pt] at (\xpos,\ypos) {$v_{\i}$};
       }
     \end{scope}
   \end{tikzpicture}
 \end{meshdiagram}
 \small\caption{A rectangular T-mesh containing a non-simple T-cycle.}\label{fig:shared}
\end{figure}

Both the ordering and the weight conditions depend on how the T-segments share vertices.
In Fig.~\ref{fig:shared}, $v_1,\ldots,v_4$ are the interior crossing vertices and $t_1,\ldots,t_{14}$ are the T-vertices.
Of the seven T-segments, three are horizontal and four are vertical.
From bottom to top, the horizontal T-segments are $[t_3,t_5]$, $[t_6,t_8]$ and $[t_9,t_{12}]$.
From left to right, the vertical T-segments are $[t_4,t_{13}]$, $[t_1,t_{10}]$, $[t_2,t_{11}]$ and $[t_7,t_{14}]$.
The cyclic dependencies on the left and right both involve the horizontal T-segment $[t_9,t_{12}]$.
Its endpoints $t_9$ and $t_{12}$ lie in the relative interiors of $[t_4,t_{13}]$ and $[t_7,t_{14}]$, respectively.
The T-cycle in Fig.~\ref{fig:shared} is non-simple in the sense of Guo et~al.~\cite[Definitions~2.1 and~2.2]{guo2015tcycles}.
All four vertices $t_9,t_{10},t_{11},t_{12}$ on $[t_9,t_{12}]$ are shared, one with each of the four vertical T-segments.
Each of the other six T-segments has exactly one vertex that lies on no other T-segment.

For $S(3,3,1,1,\Tmesh)$, the last T-segment in any ordering contributes at most one new vertex.
Thus the ordering conditions in~\cite{guo2015tcycles,li2016smoothing} are not satisfied.
Moreover, the first T-segment in any ordering has at most one vertex that lies on no other T-segment.
Even for an ordering that minimizes the upper bound, Mourrain's estimate~\cite[Theorem~3.12]{mourrain2014dimension} gives only
\[
 64\leq \dim S(3,3,1,1,\Tmesh)\leq 68,
\]
which does not determine the exact dimension.
In Huang's elimination algorithm~\cite[Algorithm~1]{huang2026homology}, the initial weight of $[t_9,t_{12}]$ is $0$ and that of each of the other six T-segments is $2$.
All seven weights fall below the threshold of $4$ required for elimination.
These sufficient conditions do not allow us to determine directly whether the homological correction term vanishes for this mesh.

We are thus led to the following question.
Does~\eqref{eq:range} imply~\eqref{eq:dim} for every standard reduced rectangular T-mesh, regardless of the number of T-cycles or the relations among them?
Equivalently, under~\eqref{eq:range}, do we always have
\[
 h(m,n,\alpha,\beta,\Tmesh)=0\;?
\]

We answer this question in the affirmative.
Our proof starts with tensor-product Hermite interpolation at the critical bidegree $(2\alpha+1,2\beta+1)$.
At this bidegree, the dimension of the polynomial space on a cell equals the total number of scalar Hermite data at its four corners.
For any prescribed values of these data, there is a unique polynomial on the cell satisfying the interpolation conditions.
Taking the Hermite data at all vertices as unknowns, we rewrite the interpolation conditions along each side of a cell as an equivalent system of compatibility equations.
The equations at each T-vertex involve only that vertex and its immediate neighbors in the two directions along the same cell side.
This gives a linear isomorphism between the spline space and the kernel of the compatibility matrix for the T-vertices.
At the critical bidegree, $h$ is precisely the difference between the number of rows of this matrix and its rank.
Proving~\eqref{eq:dim} at this bidegree thus reduces to establishing the linear independence of the compatibility equations at the T-vertices.

The key to the proof is an energy decomposition for univariate Hermite interpolation.
When the Hermite data vanish at both endpoints, we use this decomposition on adjacent subintervals to construct a block diagonal matrix.
Left multiplication by this matrix makes the univariate nearest-neighbor residual matrix symmetric positive definite.
On a tensor-product mesh with zero boundary Hermite data, we may choose at each interior vertex either the horizontal or the vertical block of nearest-neighbor equations.
We prove that the resulting coefficient matrix is nonsingular for every such choice.
The proof uses the tensor-product structure in the two coordinate directions and the fact that principal submatrices inherit symmetric positive definiteness.
We then complete the T-mesh to a tensor-product mesh and choose the directions according to the adjacency relations in the original mesh.
Invertible row operations recover the compatibility equations at the original T-vertices, proving their linear independence.
This argument requires no elimination order for the T-vertices or T-segments of the original mesh.
Comparing the dimension counts from the Hermite and smoothing cofactor representations shows that the compatibility map for edge cofactors is surjective at the critical bidegree.
With the mesh and the orders of smoothness fixed, this map remains surjective when the degree is raised in either variable.
This proves~\eqref{eq:dim} throughout the range~\eqref{eq:range}.

Section~\ref{sec:prelim} introduces rectangular T-meshes and the associated spline spaces and reviews related work on Hermite interpolation and smoothing cofactors.
Section~\ref{sec:main} states the main theorem and outlines its proof.
Section~\ref{sec:hermite} establishes the Hermite representation at the critical bidegree, and Section~\ref{sec:rank} proves that the compatibility matrix for the T-vertices has full row rank.
Section~\ref{sec:cofactor} completes the proof of the main theorem by degree elevation.
\mbox{Section~\ref{sec:discussion} concludes the paper.}

\section{Preliminaries}\label{sec:prelim}

We introduce the notation for rectangular T-meshes and the associated spline spaces and recall the Hermite interpolation results at the critical bidegree.
We then use smoothing cofactors to reduce the dimension problem to determining the rank of the compatibility map for edge cofactors.

\subsection{Rectangular T-meshes}

Let $\Omega=[a_0,a_1]\times[b_0,b_1]$ and let $\Tmesh$ be a finite partition of $\Omega$ into nondegenerate closed rectangles with sides parallel to the coordinate axes.
The interiors of the cells are pairwise disjoint.
The intersection of two distinct cells, if nonempty, is either a point or a closed line segment on the boundary of each cell.
Denote the sets of cells, vertices and mesh edges by $\Fset,\Vset,\Eset$, respectively.
The vertices include all cell corners and all intersections of horizontal and vertical mesh lines.
The union of the cell boundaries is called the \emph{mesh skeleton}.
A closed line segment joining two vertices is a \emph{mesh edge}, or simply an \emph{edge}, if it lies in the mesh skeleton and contains no other vertex in its relative interior.
An edge contained in $\partial\Omega$ is a boundary edge. All other edges are interior edges.
A single side of a cell may consist of several mesh edges~\cite{deng2006dimensions,mourrain2014dimension}.

We assume that each interior edge is incident to exactly two cells and each boundary edge to exactly one.
For any vertex $v$, any two cells containing $v$ can be joined by a sequence of cells containing $v$ such that consecutive cells share a mesh edge with endpoint $v$~\cite{schumaker2013}.
No vertex of degree two is inserted merely to divide an edge into two collinear edges~\cite{mourrain2014dimension,huang2026homology}.
We shall refer to a mesh satisfying these conventions as a \emph{standard reduced rectangular T-mesh}~\cite{deng2006dimensions}.

An interior vertex of degree three is a \emph{T-vertex}, and one of degree four is a \emph{crossing vertex}.
The direction of the two collinear edges incident to a T-vertex is called its \emph{through direction}.
Accordingly, a T-vertex is either horizontal or vertical.
Starting with an interior edge, we extend it in both directions along its supporting line until no further collinear interior edge can be added at either end.
The resulting segment is called an \emph{l-edge}~\cite{li2016smoothing}.
An l-edge with both endpoints on the boundary is a \emph{cross-cut}, one with exactly one endpoint on the boundary is a \emph{ray}, and one with two T-vertices as endpoints is a \emph{T-segment}~\cite{li2006improvement}.
The segments obtained by subdividing an l-edge at its interior crossing vertices are called \emph{composite edges} (c-edges)~\cite{deng2006dimensions,li2016smoothing}.

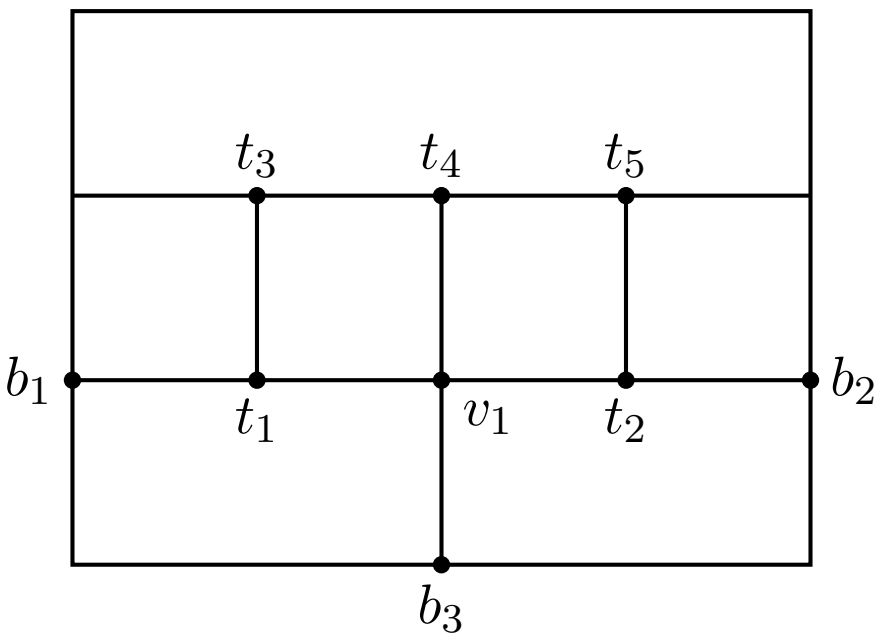
\begin{figure}[!ht]
  \centering
  % Figure 2. A rectangular T-mesh.
  \begin{meshdiagram}{.38\linewidth}{4pt}
    % Section 2.1. The mesh has seven cells, six interior vertices, one ray and two T-segments.
    \begin{tikzpicture}[x=1.27cm,y=1.27cm,line width=.80pt,line cap=butt,
        line join=miter,draw=black,text=black,
        every node/.style={inner sep=.45pt,outer sep=0pt,font=\fontsize{11}{13}\selectfont}]
      \fill[white,overlay] (-.53,-.54) rectangle (4.53,3.14);
      \draw (0,0) rectangle (4,3);
      \draw (0,1)--(4,1) (0,2)--(4,2) (2,0)--(2,2);
      \draw (1,1)--(1,2) (3,1)--(3,2);
      % Boundary vertices at the endpoints of the lower horizontal l-edge.
      \foreach \xx/\i/\pos in {0/1/left,4/2/right}
        \fill (\xx,1) circle[radius=1.7pt] node[\pos=3.4pt] {$b_{\i}$};
      % Label the interior vertices from left to right in each row.
      \foreach \xx/\yy/\i/\pos in {1/1/1/below,3/1/2/below,1/2/3/above,2/2/4/above,3/2/5/above}
        \fill (\xx,\yy) circle[radius=1.7pt] node[\pos=3.2pt] {$t_{\i}$};
      \fill (2,1) circle[radius=1.7pt] node[below right=3.65pt] {$v_1$};
      % The vertical ray runs from b_3 through v_1 to t_4.
      \fill (2,0) circle[radius=1.7pt] node[below=3.4pt] {$b_3$};
    \end{tikzpicture}
  \end{meshdiagram}
  \small\caption{The three types of l-edges in a rectangular T-mesh.}\label{fig:types}
\end{figure}

\begin{samepage}
In Fig.~\ref{fig:types}, $[b_1,b_2]$ is a cross-cut, $[b_3,t_4]$ is a ray, and $[t_1,t_3]$ and $[t_2,t_5]$ are T-segments.
The crossing vertex $v_1$ divides $[b_1,b_2]$ into two composite edges $[b_1,v_1]$ and $[v_1,b_2]$.
The first of these, $[b_1,v_1]$, consists of the two mesh edges $[b_1,t_1]$ and $[t_1,v_1]$.
\par\end{samepage}

Let $\Vset_b,\Vset_+,\Vset_T$ denote the sets of boundary vertices, interior crossing vertices and T-vertices, respectively, and let $\Vset^{\mathrm{int}}$ be the set of interior vertices. Then
\[
 \Vset=\Vset_b\cup\Vset^{\mathrm{int}},\qquad
 \Vset^{\mathrm{int}}=\Vset_+\cup\Vset_T .
\]
Both unions are disjoint.
We denote the cardinalities of $\Vset,\Vset_b,\Vset^{\mathrm{int}},\Vset_+,\Vset_T$ by $V_{\mathrm{all}},V_b,V,V_+,V_T$, respectively.
Thus $V_{\mathrm{all}}=V_b+V$ and $V=V_++V_T$.
Let $\Eset_h^{\mathrm{int}}$ and $\Eset_v^{\mathrm{int}}$ be the sets of horizontal and vertical interior edges, respectively, and put $\Eset^{\mathrm{int}}=\Eset_h^{\mathrm{int}}\cup\Eset_v^{\mathrm{int}}$.
Write $E_h=|\Eset_h^{\mathrm{int}}|$, $E_v=|\Eset_v^{\mathrm{int}}|$, $E=E_h+E_v$ and $F=|\Fset|$.

Since $\Omega$ is a single rectangle, the number of boundary edges is $V_b$. Euler's formula gives
\begin{equation}\label{eq:euler}
 F-E+V=1.
\end{equation}
The four corners of $\Omega$ have degree $2$, and all other boundary vertices have degree $3$.
Equating the sum of the vertex degrees to twice the total number of edges gives
\begin{equation}\label{eq:degree}
 2E=V_b+4V_++3V_T-4 .
\end{equation}

\subsection{Spline spaces and Hermite interpolation}

Let $m,n,\alpha,\beta\in\N_0=\{0,1,\ldots\}$.
Denote by $\mathcal P_k$ the space of real univariate polynomials of degree at most $k$, and write
\[
 \Pmn=\operatorname{span}\{x^i y^j:0\le i\le m,\ 0\le j\le n\},
 \qquad D_{m,n}=\dim\Pmn=(m+1)(n+1).
\]
A function $s\colon\Omega\to\R$ belongs to $S(m,n,\alpha,\beta,\Tmesh)$ if and only if $f_Q=s|_Q\in\Pmn$ for each cell $Q$ and, on every interior edge $e$, we have
\begin{equation}\label{eq:traces}
 \begin{aligned}
  \left.\partial_x^k(f_{Q^+}-f_{Q^-})\right|_e&=0
      &&(e\in\Eset_v^{\mathrm{int}},\ 0\le k\le\alpha),\\
  \left.\partial_y^\ell(f_{Q^+}-f_{Q^-})\right|_e&=0
      &&(e\in\Eset_h^{\mathrm{int}},\ 0\le \ell\le\beta),
 \end{aligned}
\end{equation}
where $Q^-,Q^+$ are the two cells adjacent to $e$.
No boundary conditions are imposed~\cite{deng2006dimensions}.

For fixed $\alpha,\beta$, set
\begin{equation}\label{eq:critical-orders}
 m_0=2\alpha+1,\qquad n_0=2\beta+1,\qquad d=(\alpha+1)(\beta+1).
\end{equation}
We call $(m_0,n_0)$ the \emph{critical bidegree}.
At this bidegree, the Hermite data of a spline $s$ at a vertex $v$ consist of the $d$ values
$\partial_x^k\partial_y^\ell f_Q(v)$, $0\le k\le\alpha$, $0\le\ell\le\beta$.
Here $Q$ may be any cell containing $v$. The data are independent of the choice of $Q$, as shown in \secref{sec:hermite}.

Schumaker and Wang~\cite[Theorem~2.1]{schumaker2013} studied Hermite interpolation on regular T-meshes for which tracing the endpoints of composite edges gives rise to no cyclic dependencies.
At the critical bidegree, the Hermite data at the nonhanging vertices uniquely determine the spline on such a mesh.
Once the data at both endpoints of a composite edge are known, univariate Hermite interpolation determines the data at every hanging vertex in its relative interior~\cite[Lemma~2.3 and Algorithm~2.4]{schumaker2013}.
In our setting the nonhanging vertices are precisely the boundary vertices and the interior crossing vertices.
For hierarchical T-meshes refined by cross insertion, J\"uttler et~al.~\cite[Theorem~1]{juttler2026bases} also characterized splines by the Hermite data at these two types of vertices in the case $\alpha=\beta$.

\subsection{Edge cofactors and the compatibility map}

Let $m\ge\alpha+1$ and $n\ge\beta+1$.
Assign an orientation to each interior edge $e$ and denote the cells to its left and right by $Q^+$ and $Q^-$, respectively.
By the smoothing cofactor method~\cite{huang2006smoothing,li2016smoothing}, if $e$ lies on the line $x=a_e$, the smoothness conditions across $e$ are equivalent to the existence of a unique polynomial $q_e\in\mathcal P_{m-\alpha-1,n}$ such that
\[
 f_{Q^+}-f_{Q^-}=(x-a_e)^{\alpha+1}q_e.
\]
If $e$ lies on the line $y=b_e$, the corresponding conditions are equivalent to the existence of a unique polynomial $q_e\in\mathcal P_{m,n-\beta-1}$ such that
\[
 f_{Q^+}-f_{Q^-}=(y-b_e)^{\beta+1}q_e.
\]
We call $q_e$ the \emph{smoothing cofactor} of $e$, or simply the \emph{edge cofactor}.
Denote the polynomial factor multiplying $q_e$ by $\Delta_e$ and the corresponding space of edge cofactors by $\mathcal Q^e_{m,n}$.
Both identities then take the form
\begin{equation}\label{eq:edge-factor}
 f_{Q^+}-f_{Q^-}=\Delta_e q_e,\qquad q_e\in\mathcal Q^e_{m,n}.
\end{equation}

Consider a counterclockwise circuit around an interior vertex $v=(a_v,b_v)$.
Each time we cross an edge $e$, we subtract the polynomial on the cell we enter from the polynomial on the cell we leave.
The difference is $\Delta_e q_e$ if $e$ is directed toward $v$ and $-\Delta_e q_e$ if $e$ is directed away from $v$.
The sum of these differences is zero since we return to the starting cell~\cite{huang2006smoothing,li2016smoothing}.
By~\eqref{eq:edge-factor}, each term belongs to the polynomial space
\begin{equation}\label{eq:local-target}
 \mathcal I^v_{m,n}=(x-a_v)^{\alpha+1}\mathcal P_{m-\alpha-1,n}
                  +(y-b_v)^{\beta+1}\mathcal P_{m,n-\beta-1}.
\end{equation}
Set
\[
 \begin{aligned}
 \mathcal Q_{m,n}&=\{(q_e)_{e\in\Eset^{\mathrm{int}}}\mid q_e\in\mathcal Q^e_{m,n}\},\\
 \mathcal I_{m,n}&=\{(g_v)_{v\in\Vset^{\mathrm{int}}}\mid g_v\in\mathcal I^v_{m,n}\}.
 \end{aligned}
\]
We define the \emph{compatibility map for edge cofactors}
$M_{m,n}\colon\mathcal Q_{m,n}\longrightarrow\mathcal I_{m,n}$ by specifying its component at $v$ as
\begin{equation}\label{eq:cofactor-map}
 (M_{m,n}\mathbf q)_v
 =\sum_{e\,\text{directed toward}\,v}\Delta_e q_e
  -\sum_{e\,\text{directed away from}\,v}\Delta_e q_e .
\end{equation}
The preceding argument shows that the edge cofactors of any spline satisfy $M_{m,n}\mathbf q=0$.

Conversely, if $M_{m,n}\mathbf q=0$, there exists a spline with edge cofactors $\mathbf q$.
To see this, first assign a real number to each cell. On each interior edge, take the value on the left minus the value on the right.
Any two cells can be joined by a sequence of cells in which consecutive cells share an interior edge.
Thus all the differences vanish if and only if all the cell values are equal.
It follows that the vectors of differences obtained from cell values form a space of dimension $F-1$.

Now assign an independent real variable to each interior edge.
At each interior vertex, require that the sum of the values on the incoming edges equal the sum on the outgoing edges.
These $V$ linear conditions on the edge values are independent.
Indeed, suppose that a linear combination of them vanishes identically.
Denote the coefficient at each interior vertex by $\lambda_v$ and set the coefficients at the boundary vertices equal to zero.
Comparing the coefficient of each edge variable shows that the values of $\lambda_v$ at the two endpoints of the edge coincide.
Every interior vertex can be joined to the boundary by a path of interior edges, so all the coefficients vanish.
The space of edge values satisfying these conditions has dimension $E-V$ and contains all vectors of differences obtained from cell values.
Since $E-V=F-1$ by~\eqref{eq:euler}, the two spaces coincide.

Applying this result to the coefficient of each monomial in the polynomials $\Delta_e q_e$, we recover the cell polynomials from any edge cofactors satisfying $M_{m,n}\mathbf q=0$.
Any two solutions differ by a polynomial common to all cells.
Hence the spline is unique once we prescribe $f_{Q_*}$ on a fixed cell $Q_*$.
The map $s\mapsto(s|_{Q_*},\mathbf q)$ therefore gives a linear isomorphism
\[
 S(m,n,\alpha,\beta,\Tmesh)\simeq\Pmn\times\ker M_{m,n}.
\]
It follows that
\begin{equation}\label{eq:rank-count}
 \dim S(m,n,\alpha,\beta,\Tmesh)
 =D_{m,n}+\dim\mathcal Q_{m,n}-\rank M_{m,n}.
\end{equation}
In the local coordinates $x-a_v,y-b_v$, the space $\mathcal I^v_{m,n}$ is spanned by the monomials $(x-a_v)^i(y-b_v)^j$ in $\Pmn$ with $i>\alpha$ or $j>\beta$.
Together with~\eqref{eq:edge-factor}, this gives
\begin{equation}\label{eq:cofactor-sizes}
 \begin{aligned}
   \dim\mathcal Q_{m,n}&= E_v(m-\alpha)(n+1)+E_h(m+1)(n-\beta),\\
   \dim\mathcal I_{m,n}&=(D_{m,n}-d)V .
 \end{aligned}
\end{equation}

\section{Main Result}\label{sec:main}

\begin{theorem}[Dimension of spline spaces over rectangular T-meshes]\label{thm:dim}
Let $\Tmesh$ be an arbitrary standard reduced rectangular T-mesh and let $\alpha,\beta\in\N_0$.
If $m\geq 2\alpha+1$ and $n\geq 2\beta+1$, then
\[
 \begin{aligned}
 \dim S(m,n,\alpha,\beta,\Tmesh)
 ={}&F(m+1)(n+1)-E_h(m+1)(\beta+1)\\
    &-E_v(\alpha+1)(n+1)+V(\alpha+1)(\beta+1).
 \end{aligned}
\]
\end{theorem}

\begin{remark}\label{rem:critical}
When $m=2\alpha+1$ and $n=2\beta+1$, the dimension formula in Theorem~\ref{thm:dim} reduces to
\[
 \dim S(2\alpha+1,2\beta+1,\alpha,\beta,\Tmesh)
 =(\alpha+1)(\beta+1)(V_b+V_+).
\]
Indeed, substituting these degrees into the right-hand side of~\eqref{eq:dim} and using~\eqref{eq:euler} and~\eqref{eq:degree}, we obtain
\begin{equation}\label{eq:comb-critical}
 d(4F-2E+V)=d(4+2E-3V)=d(V_b+V_+).
\end{equation}
\end{remark}

\noindent\textbf{Outline of the proof.}\quad
We use the notation in~\eqref{eq:critical-orders}. The proof of Theorem~\ref{thm:dim} consists of two steps.

\smallskip
\noindent\textbf{(1) The critical bidegree.} Let $m=m_0$ and $n=n_0$.
In \secref{sec:hermite} we use tensor-product Hermite interpolation to show that the spline space is linearly isomorphic to the space of vertex data satisfying the compatibility equations at the T-vertices.
There are $d$ data components at each vertex and $d$ linear equations at each T-vertex.
In \secref{sec:rank} we prove that these $dV_T$ equations are linearly independent by using an energy decomposition for univariate interpolation and the tensor-product completion of the mesh.
The dimension of the spline space is therefore $d(V_{\mathrm{all}}-V_T)=d(V_b+V_+)$.

\smallskip
\noindent\textbf{(2) Degree elevation.} Let $m\ge m_0$ and $n\ge n_0$, with at least one strict inequality.
In \secref{sec:cofactor} we compare the dimension obtained in the first step with~\eqref{eq:rank-count} to deduce that the compatibility map $M_{m_0,n_0}$ for edge cofactors is surjective.
For fixed orders of smoothness, the factors $\Delta_e$ in~\eqref{eq:cofactor-map} are independent of the bidegree.
Multiplying all edge cofactors by the same monomial multiplies each component on the left-hand side of the compatibility equations by that monomial.
We use this property to prove that surjectivity is preserved under degree elevation in either variable, which yields the desired dimension formula.

\section{Hermite Parametrization at the Critical Bidegree}\label{sec:hermite}

Throughout this section, let $(m,n)=(m_0,n_0)$.
On a horizontal cell side lying on the line $y=c$, the Hermite data at the two endpoints uniquely determine
$\partial_y^j f_Q(x,c)$ for $0\le j\le\beta$.
An analogous statement holds for a vertical side.
If several T-vertices lie in the relative interior of a cell side, the data at all these vertices are constrained by the same two sets of endpoint data.
We replace these constraints by an equivalent system of compatibility equations.
The equations at each T-vertex involve only that vertex and its immediate neighbors to the left and right or above and below.

\subsection{Interpolation on a cell and vertex data}

For $g\in\mathcal P_{m_0,n_0}$ and $v=(x_v,y_v)$, define
\begin{equation}\label{eq:jet}
 J_v(g)=\bigl(\partial_x^k\partial_y^\ell g(x_v,y_v)\bigr)_{
             0\le k\le\alpha,\,0\le\ell\le\beta}\in\R^d .
\end{equation}
We arrange the data in a column vector, increasing $k$ for each fixed $\ell$ and then increasing $\ell$.
All partial derivatives are taken with respect to the coordinates $x,y$ on the domain.
For $g=f_Q$, formula~\eqref{eq:jet} applies to every vertex in $\Vset\cap Q$, including the T-vertices in the relative interiors of the sides of $Q$.

For a univariate polynomial $f$ and a nonnegative integer $k$, write
\[
 j^k f(\xi)=(f(\xi),f'(\xi),\ldots,f^{(k)}(\xi))^{\transpose}.
\]
If the order-$k$ Hermite data of $f\in\mathcal P_{2k+1}$ vanish at two points $\xi_-<\xi_+$, each point is a zero of multiplicity at least $k+1$.
It follows that $f=0$.
Since $\dim\mathcal P_{2k+1}=2(k+1)$, the map $f\mapsto(j^kf(\xi_-),j^kf(\xi_+))$ is a linear isomorphism.
Taking the tensor product of the two univariate interpolation isomorphisms for $k=\alpha,\beta$ gives the linear isomorphism
\[
 \mathcal P_{m_0,n_0}\ \longrightarrow\
 \bigoplus_{v\text{ a corner of }Q}\R^d,\qquad
 g\longmapsto (J_v(g))_{v\text{ a corner of }Q} .
\]

For $s\in S(m_0,n_0,\alpha,\beta,\Tmesh)$, all cells containing $v$ give the same Hermite data at $v$.
Indeed, on a common vertical interior edge, the first equality in~\eqref{eq:traces} is a polynomial identity in $y$.
Taking derivatives of orders $0$ through $\beta$ shows that the two polynomial pieces have the same Hermite data at both endpoints of the edge.
The same argument applies to horizontal interior edges.
By local connectivity at the vertex, the data agree for all cells containing $v$.
We denote these data by $J_v(s)$.

\subsection{Endpoint and nearest-neighbor conditions on a cell side}

Let $\xi_-<\xi<\xi_+$, $a=\xi-\xi_-$ and $b=\xi_+-\xi$.
By two-point Hermite interpolation, there exist matrices $L_{a,b}^{(k)},R_{a,b}^{(k)}\in\R^{(k+1)\times(k+1)}$ depending only on $k,a,b$ such that
\begin{equation}\label{eq:propagation}
 j^k f(\xi)=L_{a,b}^{(k)}j^k f(\xi_-)+R_{a,b}^{(k)}j^k f(\xi_+),
 \qquad f\in\mathcal P_{2k+1}.
\end{equation}
The following lemma gives a criterion for Hermite data at a sequence of nodes to come from a single polynomial.

\begin{lemma}\label{lem:chain}
Let $\xi_0<\cdots<\xi_N$, $N\ge1$, and let $u_i\in\R^{k+1}$.
There is a unique $f\in\mathcal P_{2k+1}$ satisfying $j^k f(\xi_i)=u_i$ for all $i$ if and only if the data at each interior node are obtained from those at its immediate neighbors on the left and right by~\eqref{eq:propagation}.
\end{lemma}

\begin{proof}
Necessity follows from~\eqref{eq:propagation}.
Conversely, on each interval $[\xi_{i-1},\xi_i]$, form the Hermite interpolant to the endpoint data.
For any interior node $\xi_i$, the polynomial interpolating the data at $\xi_{i-1},\xi_{i+1}$ also gives the prescribed data $u_i$ at $\xi_i$.
By uniqueness of two-point Hermite interpolation, this polynomial coincides with the interpolants on both adjacent subintervals.
Thus all the subintervals have the same interpolating polynomial, uniquely determined by the data at the two outer endpoints.
\end{proof}

For a T-vertex $t$, let $u_t,v_t$ be the two vertices adjacent to $t$ in its through direction, listed in increasing order of the corresponding coordinate.
Denote the lengths of $[u_t,t]$ and $[t,v_t]$ by $a_t$ and $b_t$, respectively.
With the ordering of the data in~\eqref{eq:jet}, define
\[
\begin{array}{ll}
 L_{a,b}^x=I_{\beta+1}\otimes L_{a,b}^{(\alpha)},&
 R_{a,b}^x=I_{\beta+1}\otimes R_{a,b}^{(\alpha)},\\
 L_{a,b}^y=L_{a,b}^{(\beta)}\otimes I_{\alpha+1},&
 R_{a,b}^y=R_{a,b}^{(\beta)}\otimes I_{\alpha+1}.
\end{array}
\]
Let $\tau(t)\in\{x,y\}$ denote the through direction.
For arbitrary vertex data $J=(J_v)_{v\in\Vset}$, set
\begin{equation}\label{eq:AT}
 \begin{aligned}
  \mathcal R_t(J)&=J_t-L_{a_t,b_t}^{\tau(t)}J_{u_t}
                         -R_{a_t,b_t}^{\tau(t)}J_{v_t},\\
  A_T J&=(\mathcal R_t(J))_{t\in\Vset_T},\qquad
  A_T\in\R^{dV_T\times dV_{\mathrm{all}}}.
 \end{aligned}
\end{equation}

In~\eqref{eq:AT}, we call $\mathcal R_t$ the nearest-neighbor residual at $t$ and $A_T$ the compatibility matrix for the T-vertices.
Let $A_T^\circ$ denote the matrix obtained by deleting the columns of $A_T$ corresponding to the boundary vertex data.

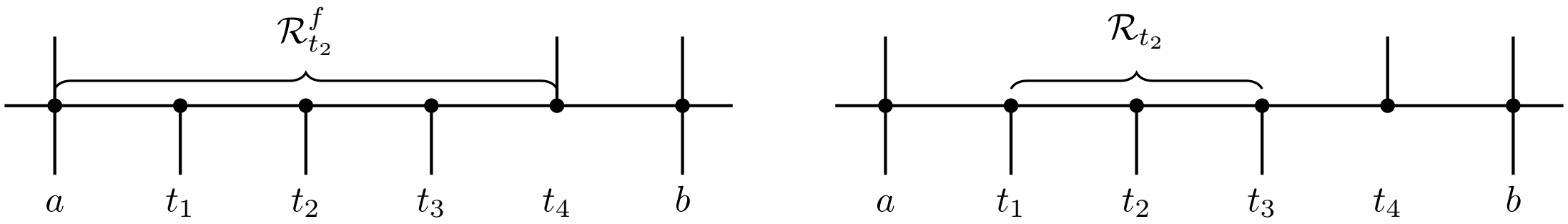
\begin{figure}[!htbp]
  \centering
  % Figure 3. Interpolation on a cell side and between nearest neighbors.
  \begin{meshdiagram}{.92\linewidth}{4pt}
    % The upper cell has bottom side [a,t_4]. Both panels evaluate the
    % residual at t_2. Its horizontal neighbors are t_1 and t_3.
    \begin{tikzpicture}[
        x=1.2cm,y=1cm,draw=black,text=black,line cap=butt,
        gridline/.style={line width=.83pt},
        span/.style={decorate,decoration={brace,amplitude=4.4pt},line width=.65pt},
        every node/.style={inner sep=0pt,outer sep=0pt},
        tag/.style={font=\fontsize{9.4}{11}\selectfont}]
      \fill[white,overlay] (-.65,-1.93) rectangle (12.3,1.31);
      \foreach \shiftx/\leftpt/\rightpt in {0/0/4,7.94/1/3}{
        \begin{scope}[xshift=\shiftx cm]
          \draw[gridline] (-.4,0)--(5.4,0);
          \foreach \i in {0,5}
            \draw[gridline] (\i,-.66)--(\i,.66);
          \foreach \i in {1,2,3}
            \draw[gridline] (\i,0)--(\i,-.66);
          \draw[gridline] (4,0)--(4,.66);
          \foreach \i in {0,...,5}
            \fill[black] (\i,0) circle[radius=1.98pt];
          \foreach \i/\symboltext in {0/a,1/t_1,2/t_2,3/t_3,4/t_4,5/b}
            \node[anchor=base] at (\i,-1.01) {$\symboltext$};
          \draw[span] (\leftpt,.16)--(\rightpt,.16);
          \ifnum\leftpt=0
            \node at (2,.71) {$\mathcal R^f_{t_2}$};
            \node[tag] at (2.5,-1.51) {(a)\enspace Endpoints $a$ and $t_4$ of the cell side};
          \else
            \node at (2,.71) {$\mathcal R_{t_2}$};
            \node[tag] at (2.5,-1.51) {(b)\enspace Nearest neighbors $t_1$ and $t_3$};
          \fi
        \end{scope}
      }
    \end{tikzpicture}
  \end{meshdiagram}
  \small\caption{Endpoint and nearest-neighbor residuals at the T-vertex $t_2$. The braces indicate the interpolation intervals $[a,t_4]$ and $[t_1,t_3]$, respectively.}\label{fig:neighbors}
\end{figure}

Each T-vertex $t$ lies in the relative interior of a side of exactly one cell.
Replacing $u_t,v_t$ in $\mathcal R_t$ by the two endpoints of this cell side and adjusting the distances accordingly gives the endpoint residual $\mathcal R_t^f$.
Let $A_f$ denote the matrix of all such residuals.
When several T-vertices lie in the relative interior of a cell side, the endpoint and nearest-neighbor residuals generally differ, as illustrated in Fig.~\ref{fig:neighbors}.

Let $z_0,\ldots,z_N$ be all the vertices on a horizontal cell side, in order of increasing abscissa.
Since a vertical mesh line cannot pass through the interior of the cell, $z_1,\ldots,z_{N-1}$ are all horizontal T-vertices.
Given arbitrary vertex data $J$, apply Lemma~\ref{lem:chain} for each $0\le j\le\beta$ with
\[
 \xi_i=x_{z_i},\qquad u_i=\bigl((J_{z_i})_{k,j}\bigr)_{k=0}^{\alpha},\qquad 0\le i\le N .
\]
The nearest-neighbor residuals at the T-vertices in the relative interior of this side all vanish if and only if their data are obtained by interpolation from the data at $z_0,z_N$.
For a vertical side, we fix $k$ and apply the same lemma in the vertical direction.
Considering all sides of all cells gives
\begin{equation}\label{eq:far-near}
 \ker A_T=\ker A_f .
\end{equation}

\subsection{The spline space and the kernel of the compatibility matrix}

\begin{lemma}[Hermite representation in terms of vertex data]\label{lem:hermite}
The map
\[
 \Phi\colon S(m_0,n_0,\alpha,\beta,\Tmesh)\longrightarrow\ker A_T,\qquad
 s\longmapsto (J_v(s))_{v\in\Vset}
\]
is a linear isomorphism.
\end{lemma}

\begin{proof}
The data of a spline on every full cell side satisfy the endpoint interpolation conditions, so~\eqref{eq:far-near} gives $A_T\Phi(s)=0$.
If all vertex data vanish, then the data at the four corners of each cell vanish.
Uniqueness of tensor-product Hermite interpolation gives $s=0$.

Let $J\in\ker A_T$.
On each cell $Q$, interpolate the data at its four corners to obtain $f_Q\in\mathcal P_{m_0,n_0}$.
Since $A_fJ=0$, we have $J_t(f_Q)=J_t$ at every T-vertex $t$ in the relative interior of a side of $Q$.
Thus the two cells adjacent to each interior edge give the same data at both endpoints of the edge.

Let $\{c\}\times[\eta_0,\eta_1]$ be a vertical interior edge and let $f^-,f^+$ be the polynomial pieces on either side.
For $0\le k\le\alpha$, the polynomial $g_k(y)=\partial_x^k(f^+-f^-)(c,y)$ has degree at most $2\beta+1$ and satisfies $j^\beta g_k(\eta_0)=j^\beta g_k(\eta_1)=0$.
Hence $g_k=0$.
The same argument applies to horizontal interior edges.
The pieces therefore satisfy~\eqref{eq:traces} and form a spline with vertex data $J$.
\end{proof}

By Lemma~\ref{lem:hermite},
\begin{equation}\label{eq:hermite-dim}
 \dim S(m_0,n_0,\alpha,\beta,\Tmesh)=dV_{\mathrm{all}}-\rank A_T .
\end{equation}
Substituting $V_{\mathrm{all}}=V_b+V_++V_T$ into~\eqref{eq:hermite-dim} and using~\eqref{eq:homology} and~\eqref{eq:comb-critical}, we obtain
\[
 h(m_0,n_0,\alpha,\beta,\Tmesh)=dV_T-\rank A_T.
\]
Thus at the critical bidegree, the dimension formula~\eqref{eq:dim} holds if and only if $A_T$ has full row rank.

\section{A Global Proof of Full Row Rank at the Critical Bidegree}\label{sec:rank}

Completing $\Tmesh$ to a tensor-product mesh may change the nearest neighbors of an original T-vertex along its through direction.
Even if the compatibility equations on the completed mesh are linearly independent, selecting the rows corresponding to the original T-vertices need not yield $A_T$.
We first consider the completed mesh with zero boundary Hermite data.
Using an energy decomposition for univariate Hermite interpolation, we prove that the nearest-neighbor residual matrix is nonsingular for every direction assignment.
We then choose the directions according to the adjacency relations in the original mesh and recover the compatibility equations at the original T-vertices by invertible row operations.

\subsection[Univariate Hermite interpolation and the nearest-neighbor residual matrix]{Univariate Hermite interpolation\\and the nearest-neighbor residual matrix}

Let $k\in\N_0$, $h>0$, and let $f\in\mathcal P_{2k+1}$ satisfy $j^kf(0)=u$ and $j^kf(h)=v$.
Since the interpolation map $(u,v)\mapsto f$ is linear, there is a symmetric positive semidefinite matrix $K^{(k)}(h)$ such that
\[
  \mathcal E_h^{(k)}(u,v)
  :=\frac12\int_0^h |f^{(k+1)}(x)|^2\,\mathrm dx
  =\frac12
  \begin{pmatrix}u\\v\end{pmatrix}^{\transpose}
  K^{(k)}(h)\begin{pmatrix}u\\v\end{pmatrix}.
\]
Partition $K^{(k)}(h)$ into blocks according to the two endpoints, using $L$ and $R$ to index both the row blocks and the column blocks.
Consider adjacent intervals $[\xi_-,\xi]$ and $[\xi,\xi_+]$ of lengths $a,b>0$, respectively.
Given the data $u,v$ at the outer endpoints $\xi_-,\xi_+$, put
\[
  G_{a,b}^{(k)}=K_{RR}^{(k)}(a)+K_{LL}^{(k)}(b),\qquad
  w_* = L_{a,b}^{(k)}u+R_{a,b}^{(k)}v .
\]
By~\eqref{eq:propagation}, $w_*$ gives the Hermite data at $\xi$ of the polynomial interpolating $u$ and $v$ on the whole interval.
If we also prescribe Hermite data $w$ at $\xi$, the nearest-neighbor residual there is $w-w_*$.

\begin{lemma}[Energy decomposition on adjacent intervals]\label{lem:energy}
The matrix $G_{a,b}^{(k)}$ is symmetric positive definite. For any $w\in\R^{k+1}$,
\begin{equation}\label{eq:energy-split}
 \mathcal E_a^{(k)}(u,w)+\mathcal E_b^{(k)}(w,v)
 =\mathcal E_{a+b}^{(k)}(u,v)
 +\frac12(w-w_*)^{\transpose}G_{a,b}^{(k)}(w-w_*).
\end{equation}
\end{lemma}

\begin{proof}
For $u=v=0$, the sum of the energies on the two intervals is $\frac12 w^{\transpose}G_{a,b}^{(k)}w$.
If this sum vanishes, the polynomial on the left interval has degree at most $k$ and its derivatives of orders $0$ through $k$ vanish at $\xi_-$.
Hence this polynomial vanishes identically, so $w=0$.

For arbitrary $u,v$, let $f_*$ be the polynomial interpolant on the whole interval, let $\widetilde f$ be the piecewise polynomial interpolant, and set $e=\widetilde f-f_*$.
Then $j^ke(\xi_-)=j^ke(\xi_+)=0$ and $j^ke(\xi)=w-w_*$.
The integrals below are taken separately over the two subintervals. Integrating by parts $k+1$ times on each subinterval, we obtain
\[
 \int_{\xi_-}^{\xi_+} f_*^{(k+1)}e^{(k+1)}\,\mathrm dx
 =(-1)^{k+1}\int_{\xi_-}^{\xi_+}f_*^{(2k+2)}e\,\mathrm dx=0.
\]
The boundary terms at the outer endpoints vanish, and those at $\xi$ cancel by continuity of the derivatives of $e$ of orders $0$ through $k$.
Thus the difference between the energies of $\widetilde f$ and $f_*$ equals the energy of $e$.
Substituting the endpoint data of $e$ on the two subintervals gives the quadratic form on the right-hand side of~\eqref{eq:energy-split}.
\end{proof}

Let $\xi_0<\cdots<\xi_N$, $N\ge2$, and $h_i=\xi_i-\xi_{i-1}$.
Denote the data at $\xi_i$ by $u_i$, set $u_0=u_N=0$, and collect the data at the interior nodes in a column vector $U$.
Define the nearest-neighbor residual matrix $D^{(k)}$ and the block diagonal matrix $\Gamma^{(k)}$ by
\[
 \begin{aligned}
   (D^{(k)}U)_i
      &=u_i-L_{h_i,h_{i+1}}^{(k)}u_{i-1}
            -R_{h_i,h_{i+1}}^{(k)}u_{i+1},\quad 1\le i<N,\\
   \Gamma^{(k)}&=\diag\bigl(G_{h_1,h_2}^{(k)},\ldots,G_{h_{N-1},h_N}^{(k)}\bigr).
 \end{aligned}
\]

\begin{proposition}\label{prop:spd}
The matrix $S^{(k)}=\Gamma^{(k)}D^{(k)}$ is symmetric positive definite.
\end{proposition}

\begin{proof}
In the total energy $\mathcal E(U)=\sum_{\ell=1}^{N}\mathcal E_{h_\ell}^{(k)}(u_{\ell-1},u_\ell)$,
only the terms with indices $i$ and $i+1$ involve $u_i$. By~\eqref{eq:energy-split},
\[
   \nabla_{u_i}\mathcal E(U)=G_{h_i,h_{i+1}}^{(k)}(D^{(k)}U)_i,\qquad
   \nabla\mathcal E(U)=\Gamma^{(k)}D^{(k)}U.
\]
Thus $S^{(k)}$ is the Hessian of $\mathcal E$, and $U^{\transpose}S^{(k)}U=2\mathcal E(U)$.
If the total energy vanishes, each polynomial piece has degree at most $k$.
Since adjacent pieces have the same Hermite data of order $k$ at their common node, all pieces are restrictions of a single polynomial.
It follows from $u_0=0$ that this polynomial vanishes identically, whence $U=0$.
\end{proof}

\subsection{Direction assignments and nonsingularity on a tensor-product mesh}

Consider a tensor-product mesh with coordinates $x_0<\cdots<x_{N_x+1}$ and $y_0<\cdots<y_{N_y+1}$, where $N_x,N_y\ge 1$.
Take $k=\alpha$ in the $x$-direction and $k=\beta$ in the $y$-direction.
Denote the corresponding matrices in Proposition~\ref{prop:spd} by $S_x=\Gamma_xD_x$ and $S_y=\Gamma_yD_y$.
Let
\[
 X=\bigoplus_{i=1}^{N_x}\R^{\alpha+1},\qquad
 Y=\bigoplus_{j=1}^{N_y}\R^{\beta+1}.
\]
We identify the space of data at the interior vertices with $Y\otimes X$.
Let $e^x_{i,k}$ and $e^y_{j,\ell}$ denote the standard basis vectors of $X$ and $Y$, respectively.
The Hermite data component for $\partial_x^k\partial_y^\ell$ at $(x_i,y_j)$ corresponds to $e^y_{j,\ell}\otimes e^x_{i,k}$.
To group the $d$ coordinates of each vertex into a block, we apply the same permutation to the rows and columns of the tensor-product matrices below.
Within each block, $k$ varies fastest, as in \secref{sec:hermite}.

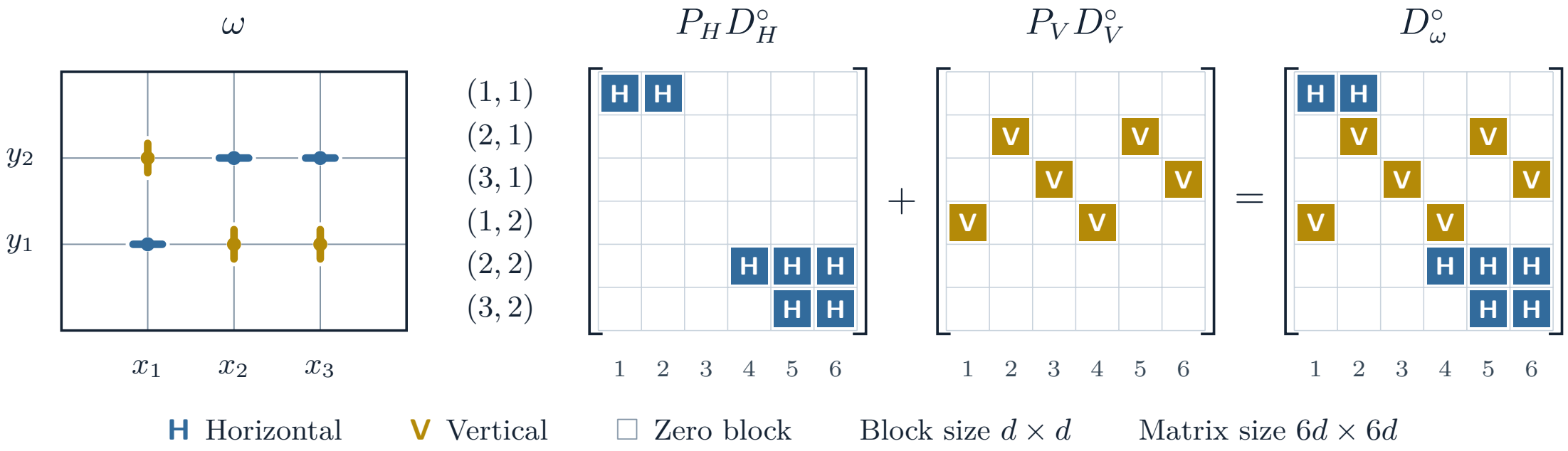
\begin{figure}[!htbp]
  \centering
  % Figure 4. A choice of directions on the tensor-product mesh.
  \begin{meshdiagram}{.92\linewidth}{4pt}
    % Tensor grid with 3 x 2 interior nodes. Order the block rows and columns
    % by (1,1),(2,1),(3,1),(1,2),(2,2),(3,2). Boundary data are set to zero.
    % H,V mark the direction of an equation, not the value of its coefficient.
    \definecolor{HColor}{HTML}{326B9C}%
    \definecolor{VColor}{HTML}{B48A08}%
    \definecolor{TypeInk}{HTML}{152334}%
    \definecolor{AxisInk}{HTML}{364756}%
    \definecolor{MeshRule}{HTML}{C8D2DC}%
    \definecolor{GridRule}{HTML}{8294A5}%
    \def\directions{1/1/H,2/1/V,3/1/V,1/2/V,2/2/H,3/2/H}%
    \def\hBlocks{1/1,1/2,5/4,5/5,5/6,6/5,6/6}%
    \def\vBlocks{2/2,2/5,3/3,3/6,4/1,4/4}%
    \begin{tikzpicture}[
     x=1cm,y=1cm,
     every node/.style={text=TypeInk,inner sep=0pt,outer sep=0pt},
     title/.style={font=\fontsize{10.5}{12}\selectfont},
     coord/.style={font=\fontsize{8.8}{10}\selectfont},
     index/.style={font=\fontsize{7.5}{9}\selectfont,text=AxisInk},
     legend/.style={font=\fontsize{8.7}{10}\selectfont},
     block/.style={minimum size=3.82mm,font=\sffamily\bfseries\fontsize{7.5}{8}\selectfont,text=white}]
    % The two coordinate axes label the same interior vertices as the block rows.
    \node[title] at (1.8,3.18) {$\omega$};
    \begin{scope}[x=.9cm,y=.9cm]
      \draw[GridRule,line width=.42pt] (0,0) grid[step=.9cm] (4,3);
      \draw[TypeInk,line width=.75pt] (0,0) rectangle (4,3);
      \foreach \i in {1,2,3} \node[coord] at (\i,-.44) {$x_{\i}$};
      \foreach \j in {1,2} \node[coord,anchor=east] at (-.30,\j) {$y_{\j}$};
      \foreach \i/\j/\dir in \directions {
        \begin{scope}[shift={(\i,\j)},line cap=round]
          \if H\dir
            \draw[white,line width=4.4pt] (-.17,0)--(.17,0);
            \draw[HColor,line width=2.25pt] (-.17,0)--(.17,0);
          \else
            \draw[white,line width=4.4pt] (0,-.17)--(0,.17);
            \draw[VColor,line width=2.25pt] (0,-.17)--(0,.17);
          \fi
          \fill[\dir Color] (0,0) circle[radius=2.08pt];
        \end{scope}
      }
    \end{scope}
    % Each row of cells represents all d equations at one node.
    \foreach \i/\j/\dir [count=\rowid] in \directions {
      \node[coord,anchor=east] at (4.94,{(6.5-\rowid)*.45}) {$({\i},{\j})$};
    }
    \foreach \stage/\offset/\formula in
     {0/5.60/{P_HD_H^\circ},1/9.23/{P_VD_V^\circ},2/12.86/{D_\omega^\circ}}{
      \begin{scope}[xshift=\offset cm]
        \node[title] at (1.35,3.18) {$\formula$};
        \draw[MeshRule,line width=.33pt] (0,0) grid[step=4.5mm] (2.7,2.7);
        \draw[TypeInk,line width=.77pt] (.045,2.735)--(-.092,2.735)--(-.092,-.035)--(.045,-.035);
        \draw[TypeInk,line width=.77pt] (2.655,2.735)--(2.792,2.735)--(2.792,-.035)--(2.655,-.035);
        \foreach \c in {1,...,6} \node[index] at ({(\c-.5)*.45},-.395) {$\c$};
        \ifnum\stage=1\else
          \foreach \r/\c in \hBlocks
            \node[block,fill=HColor] at ({(\c-.5)*.45},{(6.5-\r)*.45}) {H};
        \fi
        \ifnum\stage=0\else
          \foreach \r/\c in \vBlocks
            \node[block,fill=VColor] at ({(\c-.5)*.45},{(6.5-\r)*.45}) {V};
        \fi
      \end{scope}
    }
    \node at (8.765,1.35) {\large $+$};
    \node at (12.395,1.35) {\large $=$};
    \node[legend] at (7.52,-1.045) {%
     \textcolor{HColor}{\textsf{\textbf{H}}}\enspace Horizontal%
     \hspace{2.3em}\textcolor{VColor}{\textsf{\textbf{V}}}\enspace Vertical%
     \hspace{2.3em}\textcolor{GridRule}{$\square$}\enspace Zero block%
     \hspace{2.3em}Block size $d\times d$%
     \hspace{2.3em}Matrix size $6d\times6d$};
    % Paint the whole standalone page, including its 4 pt border.
    \begin{pgfonlayer}{paper}
      \fill[white,overlay] ([xshift=-4.5pt,yshift=-4.5pt]current bounding box.south west)
        rectangle ([xshift=4.5pt,yshift=4.5pt]current bounding box.north east);
    \end{pgfonlayer}
    \end{tikzpicture}
  \end{meshdiagram}
  \small\caption{A direction assignment $\omega$ and the nonzero block patterns of the matrices in~\eqref{eq:mix}.
The row and column blocks follow the same vertex ordering.}\label{fig:choice}
\end{figure}

Set the Hermite data at all boundary vertices equal to zero.
The horizontal and vertical nearest-neighbor residual matrices for the interior vertices are
\[
 D_H^\circ=\id_Y\otimes D_x,\qquad
 D_V^\circ=D_y\otimes\id_X ,
\]
where $\id_X,\id_Y$ are the identity operators on the respective spaces.
At each interior vertex, choose either direction and take all $d$ equations in that direction.
Denote this direction assignment by $\omega$.
Let $P_H$ and $P_V$ be the coordinate projections onto the blocks of vertices assigned the horizontal and vertical directions, respectively.
Then $P_H+P_V=\id$. As illustrated in Fig.~\ref{fig:choice}, the resulting square matrix is
\begin{equation}\label{eq:mix}
 D_\omega^\circ=P_HD_H^\circ+P_VD_V^\circ .
\end{equation}

\begin{lemma}\label{lem:mix}
For any positive mesh spacings and any direction assignment $\omega$, the matrix $D_\omega^\circ$ is nonsingular.
\end{lemma}

\begin{proof}
With the coordinates grouped by interior vertex, both $\id_Y\otimes\Gamma_x$ and $\Gamma_y\otimes\id_X$ are block diagonal.
At each vertex, one of the two corresponding diagonal blocks of $P_H$ and $P_V$ is $I_d$ and the other is zero.
Put
\[
 W_\omega=P_H(\id_Y\otimes\Gamma_x)+P_V(\Gamma_y\otimes\id_X).
\]
By Lemma~\ref{lem:energy}, each diagonal block of $W_\omega$ is symmetric positive definite, and hence so is $W_\omega$.
Write $A=\id_Y\otimes S_x$ and $B=S_y\otimes\id_X$.
Multiplying~\eqref{eq:mix} on the left by $W_\omega$ and computing one row block at a time, we obtain
\[
 W_\omega D_\omega^\circ=P_H A+P_V B.
\]
By Proposition~\ref{prop:spd}, both $S_y$ and $S_x^{-1}$ are symmetric positive definite, and hence so is $C:=BA^{-1}=S_y\otimes S_x^{-1}$.
Order the vertices assigned the horizontal direction before those assigned the vertical direction.
Reordering the rows and columns accordingly gives
\begin{equation}\label{eq:principal}
 W_\omega D_\omega^\circ A^{-1}
 =P_H+P_V C
 =\begin{pmatrix}\id_H&0\\ C_{VH}&C_{VV}\end{pmatrix}.
\end{equation}
When both directions occur, $C_{VV}$ is a principal submatrix of the symmetric positive definite matrix $C$, so the right-hand side of~\eqref{eq:principal} is nonsingular.
If only one direction occurs, the right-hand side is either $\id$ or $C$, again nonsingular.
The result follows since $W_\omega$ and $A$ are nonsingular.
\end{proof}

\subsection{Recovery of the compatibility equations on the original mesh}

Let $X_T$ and $Y_T$ denote the sets of $x$- and $y$-coordinates of the vertices of $\Tmesh$, respectively.
The vertex set of the tensor-product completion is $\widehat{\Vset}=X_T\times Y_T$.
For an original T-vertex $t$, let $u_t,v_t$ be its two neighbors in the original mesh along its through direction.
Let $F_t$ consist of all vertices of the completed mesh on $[u_t,v_t]$ except the two endpoints.
To recover the nearest-neighbor residual $\mathcal R_t$ at $t$, we assign the through direction of $t$ to every vertex in $F_t$.

\begin{lemma}\label{lem:forced}
If the through directions of $t$ and $s$ are perpendicular, then $F_t\cap F_s=\varnothing$.
\end{lemma}

\begin{proof}
If $z\in F_t\cap F_s$, then $z$ is an intersection of a horizontal and a vertical mesh line of the original mesh, so $z\in\Vset$.
By the definition of adjacent vertices, $F_t\cap\Vset=\{t\}$ and $F_s\cap\Vset=\{s\}$.
Hence $t=z=s$, contradicting the assumption that the two through directions are perpendicular.
\end{proof}

Choose either direction at each remaining interior vertex to complete the direction assignment $\omega$.
On each horizontal line of the completed mesh, group consecutive interior vertices assigned the horizontal direction, stopping at a boundary vertex or a vertex assigned the vertical direction.
Adjoin the immediate neighbor at each end of the group.
We call the resulting sequence of vertices a \emph{horizontal run} and denote it by $\sigma=(z_0,\ldots,z_N)$.
Vertical runs are defined analogously.
Each interior vertex of the tensor-product mesh is an interior vertex of exactly one run.

Let $R_\sigma\in\R^{d(N-1)\times d(N+1)}$ be the nearest-neighbor residual matrix for the interior vertices of the run, with the data columns for both endpoints retained.
If $t$ is an original T-vertex in the interior of $\sigma$, then all vertices in $F_t$ are interior to the run, so $u_t,v_t$ also belong to it.
For all such $t$, simultaneously replace the corresponding row blocks by the coefficient blocks of $\mathcal R_t$, leaving the other rows unchanged.
Denote the resulting matrix by $\widetilde R_\sigma$.

\begin{lemma}\label{lem:replace}
For each run $\sigma$, there is a nonsingular matrix $U_\sigma$ such that $\widetilde R_\sigma=U_\sigma R_\sigma$.
\end{lemma}

\begin{proof}
We give the proof for a horizontal run. Write $\xi_i=x_{z_i}$. By Lemma~\ref{lem:chain},
$J\in\ker R_\sigma$ if and only if for each $0\le j\le\beta$ there is a polynomial $f_j$ of degree at most $2\alpha+1$ such that
\[
  (J_{z_i})_{k,j}=f_j^{(k)}(\xi_i),
  \qquad 0\le i\le N,\quad 0\le k\le\alpha.
\]
The data of each $f_j$ at $u_t,v_t$ uniquely determine its data at $t$, so
$\ker R_\sigma\subseteq\ker\widetilde R_\sigma$.

Conversely, let $J\in\ker\widetilde R_\sigma$.
Fix $j$ and consider the row block replaced at an original T-vertex $t$ in the interior of the run.
Any vertices of the completed mesh in the open segments $(u_t,t)$ and $(t,v_t)$ are new, and their nearest-neighbor equations are unchanged.
By Lemma~\ref{lem:chain}, the data on $[u_t,t]$ and $[t,v_t]$ come from polynomials $f_-,f_+\in\mathcal P_{2\alpha+1}$, respectively.
Let $f\in\mathcal P_{2\alpha+1}$ interpolate the data at $u_t,v_t$.
The condition $\mathcal R_t(J)=0$ ensures that $f$ matches the prescribed Hermite data of order $\alpha$ at $t$.
Thus $f_-$ and $f$ have the same Hermite data at $u_t,t$, and $f_+$ and $f$ have the same Hermite data at $t,v_t$.
Uniqueness of two-point interpolation gives $f_-=f=f_+$, so the nearest-neighbor equations at $t$ on the completed mesh hold.
This argument uses no equations at other T-vertices and hence also applies when the replacement intervals overlap.
It follows that $\ker\widetilde R_\sigma=\ker R_\sigma$.

For each $f_j$, the data at the two endpoints of the run can be prescribed arbitrarily and determine $f_j$ uniquely.
The common kernel therefore has dimension $(2\alpha+2)(\beta+1)=2d$.
Both matrices have rank $d(N+1)-2d=d(N-1)$ and hence have full row rank.
The rows of each matrix form a basis for the orthogonal complement of the common kernel.
This proves the existence of the required nonsingular matrix $U_\sigma$.
\end{proof}

\begin{theorem}[Row rank of the compatibility matrix for the T-vertices]\label{thm:rank}
Let $\Tmesh$ be a standard reduced rectangular T-mesh and let $\alpha,\beta\in\N_0$. At the critical bidegree $(m_0,n_0)$,
\[
  \rank A_T^\circ=\rank A_T=dV_T.
\]
The corresponding spline space has dimension $d(V_b+V_+)$.
\end{theorem}

\begin{proof}
If $V_T=0$, both matrices have no rows and the dimension follows directly from~\eqref{eq:hermite-dim}.
Suppose $V_T>0$. Then $N_x,N_y\ge1$.
By Lemma~\ref{lem:forced}, there is a direction assignment $\omega$ that agrees with all the prescribed directions.
Let $D_\omega$ and $\widetilde D_\omega$ denote the residual matrices before and after replacement, respectively, with the data columns for all vertices retained.
Different runs may share data columns, but their sets of rows are disjoint.
Once the equations are grouped by run, Lemma~\ref{lem:replace} shows that all replacements can be performed by the nonsingular block diagonal matrix $\diag(U_\sigma)$.
Restoring the original row order gives a nonsingular matrix $U$ such that
$\widetilde D_\omega=UD_\omega$.
Let $C_{\mathrm{int}}$ embed the interior vertex data into the full space of vertex data by setting the boundary data to zero. Then
\[
 \widetilde D_\omega^\circ
 =\widetilde D_\omega C_{\mathrm{int}}
 =UD_\omega C_{\mathrm{int}}=UD_\omega^\circ .
\]
By Lemma~\ref{lem:mix}, $\widetilde D_\omega^\circ$ is nonsingular.

Arrange the data columns for the original interior vertices before those for the new interior vertices.
Let $S_T$ select the equations at the original T-vertices in the row order of $A_T$.
After replacement, the equations at each T-vertex $t$ involve only the data at $t,u_t,v_t$, so
\begin{equation}\label{eq:embed}
 S_T\widetilde D_\omega^\circ
 =\left[\, A_T^\circ \ \middle|\ 0 \,\right].
\end{equation}
The left-hand side of~\eqref{eq:embed} consists of $dV_T$ distinct rows of a nonsingular matrix.
Since the columns on the right corresponding to the new interior vertices are all zero, $\rank A_T^\circ=dV_T$.
Restoring the data columns for the original boundary vertices gives $\rank A_T=dV_T$ as well.
Substitution into~\eqref{eq:hermite-dim} yields
\begin{equation}\label{eq:critical-dim}
 \dim S(2\alpha+1,2\beta+1,\alpha,\beta,\Tmesh)
 =dV_{\mathrm{all}}-\rank A_T=d(V_b+V_+).\qedhere
\end{equation}
\end{proof}

Equations~\eqref{eq:comb-critical} and~\eqref{eq:critical-dim} establish Theorem~\ref{thm:dim} at the critical bidegree.
The full row rank of $A_T^\circ$ also gives the following extension property for boundary data.

\begin{corollary}\label{cor:boundary}
At the critical bidegree, the splines interpolating arbitrary prescribed Hermite data at all boundary vertices form a nonempty affine space of dimension $dV_+$.
In particular, if the mesh has no interior crossing vertices, the interpolating spline is unique.
\end{corollary}

\begin{proof}
Partition the vertex data into interior data $J_i$ and boundary data $J_b$.
Let $A_b$ be the column block of $A_T$ corresponding to $J_b$.
By Theorem~\ref{thm:rank}, the system $A_T^\circ J_i=-A_bJ_b$ has a solution for every $J_b$, and
$\dim\ker A_T^\circ=d(V_T+V_+)-dV_T=dV_+$. The assertion follows from Lemma~\ref{lem:hermite}.
\end{proof}

\clearpage
\begin{example}\label{ex:3311}
\small
\setlength{\intextsep}{9pt plus 2pt minus 1pt}
\setlength{\abovecaptionskip}{5pt}
The T-mesh in Fig.~\ref{fig:shared} has $14$ T-vertices, $4$ interior crossing vertices and $12$ boundary vertices.
For $S(3,3,1,1,\Tmesh)$, the Hermite data at each vertex have $d=4$ components.
The tensor-product completion has $30$ interior vertices, so $D_\omega^\circ$ is a square matrix of order $120$.

In Fig.~\ref{fig:completion}, the origin is at the lower left corner, the mesh spacing is $1$, and the dashed lines indicate the edges added in the completion.
On the blue segment, the left and right neighbors of the T-vertex $t=t_{13}=(2,5)$ in the original mesh are $u_t=(1,5)$ and $v_t=(5,5)$, respectively.
The open circles mark the two vertices $w_1=(3,5)$ and $w_2=(4,5)$ inserted between $t$ and $v_t$ in the completion.

\begin{figure}[!ht]
  \centering
  \begin{minipage}[b]{.395\linewidth}
    \centering
    % Figure 5. Tensor-product completion.
    \begin{meshdiagram}{1\linewidth}{1.35mm}
      % Example 5.8. Edges and vertex coordinates are in the same units as Figure 1.
      \definecolor{EdgeBlue}{HTML}{326B9C}%
      \begin{tikzpicture}[
       x=10mm,y=10mm,draw=black,line width=.37mm,line cap=butt,line join=miter,
       extension/.style={line width=.21mm,dash pattern=on 1.35mm off 1.15mm,dash phase=.675mm}]
       \fill[white,overlay] (-.2,-.2) rectangle (7.2,6.2);
       % Only intervals introduced by completion are dashed.
       \draw[extension] (0,2)--(1,2) (3,2)--(7,2)
                        (0,3)--(4,3) (6,3)--(7,3)
                        (0,4)--(2,4) (5,4)--(7,4);
       \draw[extension] (2,0)--(2,2) (2,5)--(2,6)
                        (3,0)--(3,1) (3,4)--(3,6)
                        (4,0)--(4,1) (4,4)--(4,6)
                        (5,0)--(5,3) (5,5)--(5,6);
       \draw (0,0) rectangle (7,6);
       \draw (1,0)--(1,6) (6,0)--(6,6) (0,1)--(7,1) (0,5)--(7,5);
       \draw (2,4)--(5,4)
             (3,1)--(3,4) (1,2)--(3,2) (2,2)--(2,5)
             (4,1)--(4,4) (4,3)--(6,3) (5,3)--(5,5);
       % The lower side of [1,6] x [5,6], including the interval used in Fig. 6.
       \draw[EdgeBlue,line width=.93mm,line cap=butt] (1,5)--(6,5);
       % Same convention for original and added vertices as in the block diagram.
       \foreach \i in {1,2,5} \fill[black] (\i,5) circle[radius=1.24mm];
       \foreach \i in {3,4} \draw[fill=white,line width=.39mm] (\i,5) circle[radius=1.11mm];
       \foreach \i/\name in {1/u_t,2/t,3/w_1,4/w_2,5/v_t}
          \node[anchor=base west,inner sep=0pt,outer sep=0pt,
                font=\fontsize{15.6}{17}\selectfont] at (\i+.135,5.345) {$\name$};
      \end{tikzpicture}
    \end{meshdiagram}\par
    \small\caption{Tensor-product completion of the mesh in Fig.~\ref{fig:shared}.}\label{fig:completion}
  \end{minipage}\hfill
  \begin{minipage}[b]{.575\linewidth}
    \centering
    % Figure 6. Replacement of a block row.
    \begin{meshdiagram}{1\linewidth}{2.5pt}
      % Selected columns of block row 13, in spatial order 17,13,29,30,14.
      % Each coefficient is a 4-by-4 matrix. Other columns of this row vanish.
      \definecolor{EdgeBlue}{HTML}{326B9C}%
      \begin{tikzpicture}[
        x=18.4mm,y=1mm,line cap=round,line join=round,
        every node/.style={inner sep=0pt,outer sep=0pt},
        name/.style={anchor=base,font=\fontsize{13}{14}\selectfont},
        coeff/.style={font=\fontsize{11.6}{13}\selectfont},
        original/.style={draw=black,line width=.95pt,line cap=butt},
        extended/.style={draw=black,line width=.78pt,line cap=butt,dash pattern=on .92mm off .67mm},
        link/.style={line width=.94pt,-{Stealth[length=5.6pt,width=4.45pt]}}]
        \fill[white] (-1.46,-52.2) rectangle (4.54,12.8);
        \foreach \stage/\offset/\bval/\rcol/\zcol in {Before/0/1/2/4,After/-34/3/4/2}{
         \begin{scope}[yshift=\offset mm]
          \node[anchor=east,font=\fontsize{11.3}{13}\selectfont] at (-.635,-2.05) {\stage};
          % x=1,2,3,4,5 in the mesh are drawn at x=0,1,2,3,4 locally.
          % The original crossing has two solid arms. At a downward T-junction
          % only the upper arm is new. Both arms are new at w_1 and w_2.
          \draw[original] (0,-4.45)--(0,4.45);
          \foreach \i in {1,4} \draw[original] (\i,-4.45)--(\i,0);
          \foreach \i in {1,2,3,4} \draw[extended] (\i,1.34)--(\i,4.96);
          \foreach \i in {2,3} \draw[extended] (\i,-1.34)--(\i,-4.96);
          \draw[original] (-.22,0)--(0,0);
          \draw[EdgeBlue,line width=2.28pt,line cap=butt] (0,0)--(4.22,0);
          \draw[link] (.068,1.48) .. controls (.244,9.52) and (.756,9.52) .. (.932,1.48);
          \draw[link] ({\rcol-.068},1.48) .. controls ({\rcol-.068-.176*\bval},9.52)
                       and ({1.068+.176*\bval},9.52) .. (1.068,1.48);
          \node[coeff] at (.50,10.65) {$a=1$};
          \node[coeff] at ({1+.5*\bval},10.65) {$b=\bval$};
          % All markers stay at the same positions. Only the right arc changes.
          \foreach \i in {0,1,4} \fill (\i,0) circle[radius=3.38pt];
          \foreach \i in {2,3} \draw[line width=1pt,fill=white] (\i,0) circle[radius=3.05pt];
          \foreach \i/\name in {0/u_t,1/t,2/w_1,3/w_2,4/v_t}
            \node[name] at (\i,-8.58) {$\name$};
          \begin{scope}[yshift=-14.4mm]
           \draw[line width=.72pt,line cap=rect]
             (-.39,3.4)--(-.47,3.4)--(-.47,-3.4)--(-.39,-3.4)
             (4.39,3.4)--(4.47,3.4)--(4.47,-3.4)--(4.39,-3.4);
           \node[coeff] at (0,0) {$-L^x_{1,\bval}$};
           \node[coeff] at (1,0) {$I_4$};
           \node[coeff] at (\rcol,0) {$-R^x_{1,\bval}$};
           \node[coeff] at (3,0) {$0$};
           \node[coeff] at (\zcol,0) {$0$};
          \end{scope}
         \end{scope}
        }
      \end{tikzpicture}
    \end{meshdiagram}\par
    \small\caption{Interpolation intervals and row block replacement at the T-vertex $t$.}\label{fig:replace}
  \end{minipage}
\end{figure}

The five column blocks in Fig.~\ref{fig:replace} are ordered by the $x$-coordinates of the vertices, from left to right.
To recover the compatibility equations at $t$, we replace $w_1$ by $v_t$ as the right endpoint of the interpolation interval.
The distance parameters $(a,b)$ thus change from $(1,1)$ to $(1,3)$.
The nearest-neighbor equations at $w_1,w_2$ remain unchanged.

The $14$ row blocks in Fig.~\ref{fig:sparsity} correspond to the $14$ T-vertices of the original mesh.
The column blocks are grouped by T-vertices, interior crossing vertices and new interior vertices.
The row blocks are ordered lexicographically by $(y,x)$, as are the column blocks within each group.
In row block $13$, corresponding to $t$, the term for the right endpoint moves from column block $29$ ($w_1$) to column block $14$ ($v_t$).

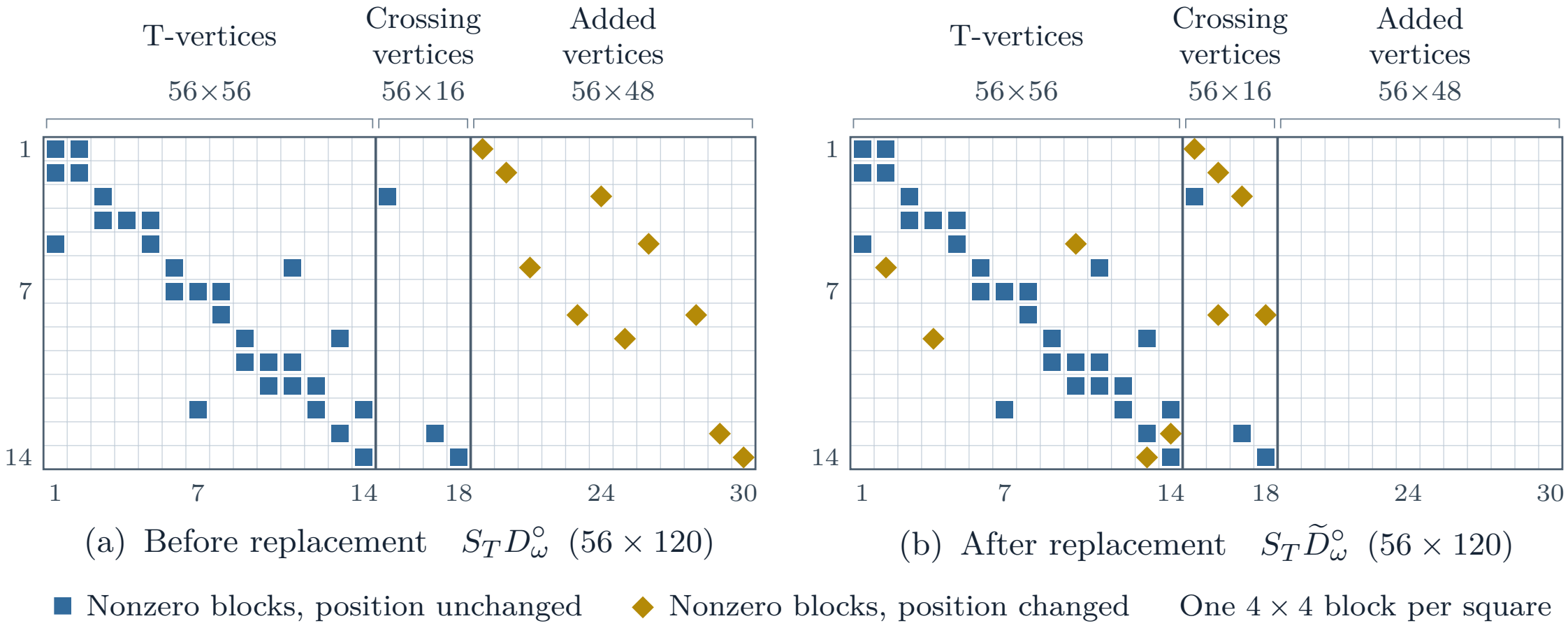
\begin{figure}[!ht]
  \centering
  % Figure 7. Nonzero blocks before and after row replacement.
  \begin{meshdiagram}{.94\linewidth}{4pt}
    \definecolor{FixedBlue}{HTML}{326B9C}%
    \definecolor{ChangeGold}{HTML}{B48A08}%
    \definecolor{TypeInk}{HTML}{152334}%
    \definecolor{AxisInk}{HTML}{364756}%
    \definecolor{MeshRule}{HTML}{C8D2DC}%
    \definecolor{BorderRule}{HTML}{4D5F70}%
    \definecolor{GroupRule}{HTML}{748595}%
    % Block columns 1:(3, 1) 2:(4, 1) 3:(1, 2) 4:(2, 2) 5:(3, 2) 6:(4, 3) 7:(5, 3) 8:(6, 3) 9:(2, 4) 10:(3, 4) 11:(4, 4) 12:(5, 4) 13:(2, 5) 14:(5, 5) 15:(1, 1) 16:(6, 1) 17:(1, 5) 18:(6, 5) 19:(2, 1) 20:(5, 1) 21:(4, 2) 22:(5, 2) 23:(6, 2) 24:(1, 3) 25:(2, 3) 26:(3, 3) 27:(1, 4) 28:(6, 4) 29:(3, 5) 30:(4, 5)
    \def\blocksBoth{1/1,1/2,2/1,2/2,3/3,3/15,4/3,4/4,4/5,5/1,5/5,6/6,6/11,7/6,7/7,7/8,8/8,9/9,9/13,10/9,10/10,10/11,11/10,11/11,11/12,12/7,12/12,12/14,13/13,13/17,14/14,14/18}%
    \def\blocksBefore{1/19,2/20,3/24,5/26,6/21,8/23,8/28,9/25,13/29,14/30}%
    \def\blocksAfter{1/15,2/16,3/17,5/10,6/2,8/16,8/18,9/4,13/14,14/13}%
    \begin{tikzpicture}[
     x=2.35mm,y=2.35mm,
     every node/.style={text=TypeInk,inner sep=0pt,outer sep=0pt},
     group/.style={font=\fontsize{8.5}{10}\selectfont,align=center},
     size/.style={font=\fontsize{8.2}{9}\selectfont,text=AxisInk},
     tick/.style={font=\fontsize{7.4}{8}\selectfont,text=AxisInk},
     tag/.style={font=\fontsize{9.3}{11}\selectfont},
     legend/.style={font=\fontsize{8.4}{10}\selectfont}]
    \foreach \stage/\shift in {0/0,1/34}{
      \begin{scope}[xshift=\shift*2.35mm]
        % All three groups have an identical white background.
        \draw[step=2.35mm,draw=MeshRule,line width=.26pt] (0,0) grid (30,14);
        \draw[BorderRule,line width=.55pt] (0,0) rectangle (30,14);
        \foreach \i in {14,18}
          \draw[BorderRule,line width=.72pt] (\i,0)--(\i,14);
        \foreach \r/\c in \blocksBoth{
          \fill[FixedBlue] (\c-.865,14-\r+.135) rectangle ++(.73,.73);
        }
        \ifnum\stage=0 \let\changed\blocksBefore \else \let\changed\blocksAfter \fi
        \foreach \r/\c in \changed{
          \fill[ChangeGold] (\c-.5,14-\r+.965)
            --++(.465,-.465)--++(-.465,-.465)--++(-.465,.465)--cycle;
        }
        \foreach \k in {1,7,14}
          \node[tick,anchor=east] at (-.47,14.5-\k) {$\k$};
        \foreach \k in {1,7,14,18,24,30}
          \node[tick] at (\k-.5,-.98) {$\k$};
        \foreach \mid/\ww/\labeltext in {7/56/T-vertices,16/16/{Crossing\\vertices},24/48/{Added\\vertices}}{
          \node[group] at (\mid,18.28) {\labeltext};
          \node[size] at (\mid,15.88) {$56\mathord{\times}\ww$};
        }
        \foreach \leftx/\rightx in {0/14,14/18,18/30}
          \draw[GroupRule,line width=.36pt]
            (\leftx+.13,14.37)--(\leftx+.13,14.76)
             --(\rightx-.13,14.76)--(\rightx-.13,14.37);
        \ifnum\stage=0
          \node[tag] at (15,-3.12)
            {(a)\enspace Before replacement\quad $S_TD_\omega^\circ$\enspace $(56\times120)$};
        \else
          \node[tag] at (15,-3.12)
            {(b)\enspace After replacement\quad $S_T\widetilde D_\omega^\circ$\enspace $(56\times120)$};
        \fi
      \end{scope}
    }
    \node[legend] at (32,-5.86) {%
      \raisebox{.1ex}{\textcolor{FixedBlue}{\rule{4.85pt}{4.85pt}}}\enspace Nonzero blocks, position unchanged%
      \hspace{1.65em}%
      \raisebox{.05ex}{\textcolor{ChangeGold}{\rotatebox[origin=c]{45}{\rule{4.4pt}{4.4pt}}}}\enspace Nonzero blocks, position changed%
      \hspace{1.65em}One $4\times4$ block per square};
    % Paint the whole standalone page, including its 4 pt border.
    \begin{pgfonlayer}{paper}
      \fill[white,overlay] ([xshift=-4.5pt,yshift=-4.5pt]current bounding box.south west)
        rectangle ([xshift=4.5pt,yshift=4.5pt]current bounding box.north east);
    \end{pgfonlayer}
    \end{tikzpicture}
  \end{meshdiagram}
  \small\caption{Nonzero block patterns for the original T-vertices before and after replacement.}\label{fig:sparsity}
\end{figure}

After replacement, all $12$ column blocks of $S_T\widetilde D_\omega^\circ$ corresponding to the new interior vertices are zero, i.e.,
\[
 S_T\widetilde D_\omega^\circ
   =\left[\,A_T^\circ\ \middle|\ 0_{56\times48}\,\right].
\]
Since $\widetilde D_\omega^\circ$ is nonsingular, the $56$ selected rows are linearly independent, so $\rank A_T^\circ=\rank A_T=56$.
By~\eqref{eq:hermite-dim},
\[
  \dim S(3,3,1,1,\Tmesh)=4(14+4+12)-56=64.
\]
\end{example}

\section{Degree Elevation and the Dimension Formula}\label{sec:cofactor}

If we start at the critical bidegree and raise the degree in either variable, the Hermite data at the four corners of a cell no longer determine the polynomial on that cell uniquely.
For a fixed mesh, fixed orientations of the interior edges and fixed orders of smoothness, the signs and the polynomial factors $\Delta_e$ in~\eqref{eq:cofactor-map} are independent of the bidegree.
We use this property to extend surjectivity from the critical bidegree to the full range~\eqref{eq:range}.

\subsection{Preservation of surjectivity under degree elevation}

\begin{lemma}\label{lem:elevate}
Let $m_1\geq\alpha+1$ and $n_1\geq\beta+1$.
If $M_{m_1,n_1}$ is surjective, then $M_{m,n}$ is surjective for all $m\geq m_1$ and $n\geq n_1$.
\end{lemma}

\begin{proof}
Put $\mu=m-m_1$ and $\nu=n-n_1$. For any $a,b\in\N_0$, we have
\[
  \mathcal P_{a+\mu,b+\nu}
  =\sum_{k=0}^{\mu}\sum_{\ell=0}^{\nu}x^ky^\ell\mathcal P_{a,b}.
\]
Indeed, the right-hand side is contained in the left-hand side.
Conversely, for any monomial $x^iy^j$ on the left, take
$k=\max\{0,i-a\}$ and $\ell=\max\{0,j-b\}$.
Then $k\le\mu$, $\ell\le\nu$ and $x^{i-k}y^{j-\ell}\in\mathcal P_{a,b}$.
Since $m_1-\alpha-1,n_1-\beta-1\ge0$, we can apply this decomposition to the cofactor space of each interior edge and the polynomial space associated with each interior vertex.
By~\eqref{eq:edge-factor} and~\eqref{eq:local-target}, we obtain
\begin{equation}\label{eq:cofactor-generation}
\begin{aligned}
  \mathcal Q_{m,n}
     &=\sum_{k=0}^{\mu}\sum_{\ell=0}^{\nu} x^ky^\ell\mathcal Q_{m_1,n_1},\\
  \mathcal I_{m,n}
     &=\sum_{k=0}^{\mu}\sum_{\ell=0}^{\nu} x^ky^\ell\mathcal I_{m_1,n_1}.
\end{aligned}
\end{equation}
Here multiplication by a monomial acts componentwise.
By~\eqref{eq:cofactor-map}, for any $\boldsymbol\eta\in\mathcal Q_{m_1,n_1}$ and integers $k,\ell$ with $0\le k\le\mu$ and $0\le \ell\le\nu$, we have
\begin{equation}\label{eq:cofactor-commute}
  M_{m,n}(x^ky^\ell\boldsymbol\eta)=x^ky^\ell M_{m_1,n_1}(\boldsymbol\eta).
\end{equation}
It follows from~\eqref{eq:cofactor-generation}, \eqref{eq:cofactor-commute} and the surjectivity of $M_{m_1,n_1}$ that
\[
  \operatorname{im} M_{m,n}
  =\sum_{k=0}^{\mu}\sum_{\ell=0}^{\nu} x^ky^\ell\operatorname{im}M_{m_1,n_1}
  =\sum_{k=0}^{\mu}\sum_{\ell=0}^{\nu} x^ky^\ell\mathcal I_{m_1,n_1}
  =\mathcal I_{m,n}.
  \qedhere
\]
\end{proof}

\subsection{Proof of the main theorem}

At the critical bidegree $(m_0,n_0)$, we have $D_{m_0,n_0}=4d$.
By~\eqref{eq:cofactor-sizes}, \eqref{eq:euler} and~\eqref{eq:comb-critical},
\[
  D_{m_0,n_0}+\dim\mathcal Q_{m_0,n_0}-\dim\mathcal I_{m_0,n_0}
  =d(4+2E-3V)=d(V_b+V_+).
\]
Comparing~\eqref{eq:rank-count} with the Hermite representation~\eqref{eq:hermite-dim} gives
\begin{equation}\label{eq:rank-bridge}
 \dim\mathcal I_{m_0,n_0}-\rank M_{m_0,n_0}=dV_T-\rank A_T .
\end{equation}
Thus $M_{m_0,n_0}$ is surjective if and only if $A_T$ has full row rank.

\begin{proof}[Proof of Theorem~\ref{thm:dim}]
By Theorem~\ref{thm:rank}, $\rank A_T=dV_T$. Hence~\eqref{eq:rank-bridge} implies that $M_{m_0,n_0}$ is surjective.
Lemma~\ref{lem:elevate} now gives $\rank M_{m,n}=\dim\mathcal I_{m,n}$ for all $m\ge 2\alpha+1$ and $n\ge 2\beta+1$.
Substituting into~\eqref{eq:rank-count} and using~\eqref{eq:cofactor-sizes} and $1+E-V=F$, we obtain the dimension formula~\eqref{eq:dim},
\begin{align*}
 \dim S(m,n,\alpha,\beta,\Tmesh)
  &=D_{m,n}+\dim\mathcal Q_{m,n}-\dim\mathcal I_{m,n}\\
  &=F(m+1)(n+1)-E_h(m+1)(\beta+1)\\
  &\quad -E_v(\alpha+1)(n+1)+V(\alpha+1)(\beta+1).\qedhere
\end{align*}
\end{proof}

\begin{example}\label{ex:6421}
Consider $S(6,4,2,1,\Tmesh)$ on the T-mesh in Fig.~\ref{fig:shared}.
For $(\alpha,\beta)=(2,1)$, we have $d=6$ and the critical bidegree is $(5,3)$.
Theorem~\ref{thm:rank} gives $\rank A_T=6\cdot14=84$. Substituting this value into~\eqref{eq:rank-bridge} shows that $M_{5,3}$ is surjective.

We raise the bidegree from $(5,3)$ to $(6,4)$ by taking $\mu=\nu=1$.
By~\eqref{eq:cofactor-generation}, any $\mathbf g\in\mathcal I_{6,4}$ can be written as
\[
 \mathbf g=\mathbf g_{00}+x\mathbf g_{10}+y\mathbf g_{01}+xy\mathbf g_{11},
 \qquad \mathbf g_{ij}\in\mathcal I_{5,3}\quad (i,j=0,1).
\]
Choose $\mathbf q_{ij}\in\mathcal Q_{5,3}$ such that $M_{5,3}\mathbf q_{ij}=\mathbf g_{ij}$.
By~\eqref{eq:cofactor-commute},
\[
 M_{6,4}(\mathbf q_{00}+x\mathbf q_{10}+y\mathbf q_{01}+xy\mathbf q_{11})
 =\mathbf g_{00}+x\mathbf g_{10}+y\mathbf g_{01}+xy\mathbf g_{11}=\mathbf g .
\]
Thus $M_{6,4}$ is surjective.

Degree elevation enlarges the cofactor space from $\mathcal P_{2,3}$ to $\mathcal P_{3,4}$ on each vertical interior edge and from $\mathcal P_{5,1}$ to $\mathcal P_{6,2}$ on each horizontal interior edge.
Substituting $E_v=16$, $E_h=17$ and $V=18$ into~\eqref{eq:cofactor-sizes} gives
\[
 \dim\mathcal Q_{6,4}=16\cdot4\cdot5+17\cdot7\cdot3=677,\qquad
 \dim\mathcal I_{6,4}=18(35-6)=522.
\]
It follows from~\eqref{eq:rank-count} that
\[
 \dim S(6,4,2,1,\Tmesh)=35+677-522=190.
\]
\end{example}

\section{Conclusion}\label{sec:discussion}

We have proved that the dimension formula~\eqref{eq:dim} holds for every standard reduced rectangular T-mesh when $m\ge 2\alpha+1$ and $n\ge 2\beta+1$, without any restriction on the number of T-cycles or the relations among them.
At the critical bidegree, tensor-product Hermite interpolation reduces the dimension problem to establishing the linear independence of the compatibility equations at the T-vertices.
By assigning directions on the completed mesh and applying invertible row operations, we proved that the compatibility matrix for the T-vertices has full row rank.
This is equivalent to the surjectivity of the compatibility map for edge cofactors at the critical bidegree. Surjectivity is preserved under degree elevation in either variable.

In the range $m<2\alpha+1$ or $n<2\beta+1$, there are examples of T-meshes for which the dimension of the spline space depends on the positions of the vertices~\cite{li2011instability,berdinsky2012instability}.
For fixed degrees and smoothness orders, which combinatorial conditions ensure that the dimension is independent of the geometric realization of the mesh?
In particular, can the crossing-vertex-relationship graph (CVR graph)~\cite{deng2013biquadratic}, together with information about how T-segments meet, yield sufficient conditions for dimensional stability?
We plan to investigate these questions in future work.

\section*{Acknowledgments}
The authors thank Chongjun Li, Xin Li and Bingru Huang for helpful discussions.

\begingroup
\small
\linespread{1.0}\selectfont
\raggedright

\endgroup
\end{document}